\documentclass[a4paper,12pt,reqno]{amsart}
\usepackage{amsaddr}
\usepackage{amsmath,amscd,amsfonts,mathtools,amsthm,amssymb,tikz-cd,varwidth,dsfont}
\usepackage{latexsym}
\usepackage{booktabs}
\usepackage{float}
\usepackage{tabularx}
\usepackage{url}
\theoremstyle{plain}
\newtheorem{theorem}{Theorem}[section]
\newtheorem{lemma}[theorem]{Lemma}
\newtheorem{corollary}[theorem]{Corollary}
\newtheorem{proposition}[theorem]{Proposition}
\newtheorem*{thmA}{Theorem A}
\newtheorem*{thmB}{Theorem B}

\theoremstyle{definition}

\theoremstyle{remark}
\newtheorem{remark}[theorem]{Remark}

\newtheorem{question*}{Question}
\title{The harmonic mean of element orders and the solvability of finite groups}
\author{Tushar Halder and Sachin Ballal$^*$}
\address{ \textup{School of Mathematics and Statistics, University of Hyderabad, \\Hyderabad-500046, India}}
\thanks{*corresponding author\\ \emph{Email addresses:} \texttt{24mmpp03@uohyd.ac.in} (Tushar Halder), \texttt{sachinballal@uohyd.ac.in} (Sachin Ballal)\\The first author was supported by CSIR JRF File No. 09/0414(22038)/2025-EMR-I}
\begin{document}
	\begin{abstract}
		Let $G$ be a finite group. Denote the harmonic mean of element orders of $G$ by  \[h_m(G)=\frac{|G|}{m(G)},\hspace{0.2cm}\text{where}\hspace{0.2cm}m(G)=\sum_{x\in G}\frac{1}{o(x)}\] and $o(x)$ denotes the order of $x\in G$. In this paper, we answer a question raised by Ple{\c{s}}ca and T{\u{a}}rn{\u{a}}uceanu \cite{plecsca2026criterion}, that is we prove that $h_m(G)<h_m(A_5)=\frac{1800}{599}$ implies $G$ is solvable. Moreover, $A_5$ is characterized among all finite groups by the harmonic mean of its element orders. We also determine the structure of finite groups that have odd order or is abelian or has order divisible by a prime $p\ge 5$ with $h_m(G)<\frac{1800}{599}$. \vspace{0.2cm}\\
		\textbf{Keywords:} Harmonic mean, element orders, solvability, alternating group.\\
		\textbf{MSC subject classification (2020):} 20D10, 20D60, 20F16.
	\end{abstract}
	\maketitle
	\section{Introduction}
	Studying the properties of groups using the sum of element orders and their reciprocals has gained significant interest (see for instance \cite{amiri}, \cite{brandl}, \cite{maj}, \cite{marcel}, \cite{kukhro}, \cite{plecsca2026criterion}). For a finite group $G$, the harmonic mean of element orders of $G$ is denoted by  \[h_m(G)=\frac{|G|}{m(G)},\hspace{0.2cm}\text{where}\hspace{0.2cm}m(G)=\sum_{x\in G}\frac{1}{o(x)}\] and $o(x)$ is the order of $x\in G$. In \cite{harm}, Ple{\c{s}}ca and T{\u{a}}rn{\u{a}}uceanu studied supersolvability of finite group $G$ using $h_m(G)$. In \cite{plecsca2026criterion}, they proved that $h_m(G)<\frac{60}{23}$ implies $G$ is solvable and raised the following:\vspace{0.2cm}\\
	\textbf{Question:} \emph{For a finite group $G$, is it true that if $h_m(G)<h_m(A_5)$, then $G$ is solvable? Moreover, is $A_5$ determined by its harmonic mean of element orders?} \vspace{0.2cm}\par 
	In \cite{asboei2026solvability}, Asboei improved the solvability criterion of \cite{plecsca2026criterion} by proving that $h_m(G) \le \frac{30}{11}$ implies that $G$ is solvable and characterized $A_5$ using $h_m(G)$ in the family of finite non-abelian simple groups. \par 
	Note that \[h_m(A_5)=\frac{1800}{599}=3.005008\dots \]
	Here we consider the reciprocal $\epsilon(G)$ of $h_m(G)$, that is \[\epsilon(G)=\frac{1}{h_m(G)}=\frac{1}{|G|}\sum_{x\in G}\frac{1}{o(x)}.\]
	In \cite{maj}, Herzog, Longobardi and Maj obtained a criteria for solvability of finite groups using arithmetic mean of element orders. In this paper, we answer the above question of Ple{\c{s}}ca and T{\u{a}}rn{\u{a}}uceanu \cite{plecsca2026criterion}, thereby establishing another criterion for solvability of finite groups using harmonic mean of element orders. We also determine the structure of groups that have odd order or is abelian or has order divisible by a prime $p\ge 5$ with $h_m(G)<\frac{1800}{599}$. The following are the main results of this paper.
	\begin{thmA}\footnote{The proof of Theorem A appeared in the preliminary version of this manuscript (arXiv:2612.18452v1) dated December 11, 2026.}\label{thmA} 
		Let $G$ be a finite group. If $h_m(G)<h_m(A_5)=\frac{1800}{599}$, then $G$ is solvable. Moreover, $h_m(G)=h_m(A_5)$ if and only if $G\cong A_5$.
	\end{thmA}
	\begin{thmB}\label{thmB}
		Let $G$ be a finite group of odd order or is abelian or has order divisible by a prime $p\ge 5$. Then $h_m(G)<\frac{1800}{599}$ if and only if $G$ is isomorphic to one of the groups in Table 1.
	\begin{table}[htbp]
			\centering
			\renewcommand{\arraystretch}{1.2}
			\setlength{\abovecaptionskip}{1pt}
			\setlength{\belowcaptionskip}{1pt}
			\begin{tabularx}{\textwidth}{|
					>{\raggedright\arraybackslash}p{0.45\textwidth}|
					>{\raggedright\arraybackslash}X|}
				\hline
				\textbf{Condition on $|G|$} & \textbf{Structure of $G$} \\
				\hline
				Largest prime divisor at least $13$ & No such groups exist \\
				\hline
				Largest prime divisor $11$ & $D_{22}$ \\
				\hline
				Largest prime divisor $7$
				& $D_{14}\times C_2^k$, where $0\le k\le 2$. \\
				\hline
				Largest prime divisor $5$
				& $C_5$, $C_5\rtimes C_4$ with faithful action, $D_{30}$,
				$D_{40}$, $D_{10}\times C_2^k$ for $k\ge 0$,
				$\operatorname{Dih}(C_5^k)$ for $k\ge 2$ and
				$\operatorname{Dih}(C_5^2)\times C_2$. \\
				\hline
				Groups of order $3^k$, $k\ge 0$
				& The trivial group and all finite groups of exponent $3$. \\
				\hline
				Abelian of even order with prime divisors in $\{2,3\}$
				& $C_2^k$ for $k\ge 1$, $C_4\times C_2^k$ for $k\ge 0$,
				$C_4^2$, $C_6$ and $C_6\times C_2$. \\
				\hline
			\end{tabularx}\vspace{0.2cm}
			\caption{}
		\end{table}
	\end{thmB} 
	 Here $C_n$ denotes the cyclic group of order $n$, $D_{2n}$ is the dihedral group of order $2n$ and for an abelian group $A$, $\operatorname{Dih}(A)$ is the generalized dihedral group. For a map $\varphi:G_1\to G_2$ of groups and $g_2\in G_2$, the fiber over $g_2$ is $\varphi^{-1}(g_2)=\{g_1\in G_1\mid \phi(g_1)=g_2\}$. In case $\varphi$ is a surjection, we call $g_1$ a lift of $g_2$. For concepts and notations in character theory and group theory we refer \cite{character}, \cite{isaacs2008finite}, \cite{djsr}, etc. Throughout the paper, $G$ denotes a finite group.
	\section{The harmonic mean of \\finite non-solvable groups}
	In this section, we prove three lemmas which will be useful in establishing the solvability criteria as in Theorem A. Moreover, we characterize $A_5$ using $h_m(G)$ in the family of finite non-solvable groups.\par We denote the number of elements of $G$ of order 2 and 3 by $i_2(G)$ and $i_3(G)$, respectively. The set of primes dividing $|G|$ is denoted by $\Pi(G)$. Let \[T(G)=\sum_{\chi\in \text{Irr}(G)}\chi(1),\] where $\text{Irr}(G)$ is the set of irreducible complex characters of $G$. It is well known that
	\begin{align}\label{eq4}
		i_2(G)+1\le T(G)
	\end{align} 
	(see for instance \cite{character}). We essentially need the following results.
	\begin{proposition}[Potter \cite{potter}]\label{prop1} 
		Let $H$ be a subgroup of $G$ and $p$ the smallest prime divisor of $|H|$. If $\theta$ is
		an automorphism of $G$ which inverts $H$ pointwise and if $r(G,\theta)>\frac{1}{p}$, then \[[G:C_G(H)]\le \frac{p-1}{p\cdot r(G,\theta)-1}.\] 
	\end{proposition}
	\begin{proposition}[Burness and Scott \cite{burness}]\label{prop2}
		Let $G$ be a non-solvable finite group. Then \[i_3(G)\le \frac{7|G|}{20}-1.\]
	\end{proposition} 
	\begin{proposition}[Pan and Li \cite{pan}]\label{prop3}
		Let $p\ge 7$ be a prime. Write
		\begin{align*}
			g_1(p)=p-1\hspace{0.5cm}\text{if}\hspace{0.2cm}p\equiv 3\ (\text{mod}\ 4),\\ 
			g_1(p)=\frac{p(p^2-1)}{p^2+p+2} \hspace{0.5cm}\text{if}\hspace{0.2cm}p\equiv 1\ (\text{mod}\ 4),
		\end{align*}
		and 
		\begin{align*}
			g_2(p)=\frac{p(p-2)}{p-1}.
		\end{align*}
		If $G$ is a finite group, $p\ge 7$ is a prime and $G$ is non-$p$-solvable, then one of the following
		cases holds: 
		\begin{align*}
			T(G)=\frac{|G|}{g_1(p)}, \hspace{0.6cm} T(G)=\frac{|G|}{g_2(p)}, \hspace{0.6cm} T(G)\le\frac{|G|}{p-1}.
		\end{align*}
	\end{proposition}
	\begin{proposition}[\cite{maj}]\label{prop4}
		Let G be a finite simple group with $\Pi(G) \subseteq\{2,3,5,7,11,13\}$ and $|\Pi(G)|=3$, then $G$ is isomorphic to one of the following groups:
		\[A_5,\hspace{0.1cm}A_6,\hspace{0.1cm}S_4(3)\cong U_4(2), \hspace{0.1cm}L_2(7),\hspace{0.1cm}L_2(8), \hspace{0.1cm}L_3(3),\hspace{0.1cm} U_3(3).\]
	\end{proposition}
	\begin{proposition}[Potter \cite{potter}]\label{prop5}
		Let $G$ be a finite group and $\theta$ an automorphism of $G$ with $r(G, \theta) > \frac{4}{15}$
		then G is solvable.
	\end{proposition}
	We essentially need the following lemmas throughout the paper.
	\begin{lemma}\label{lemma1}
		If $N\trianglelefteq G$, then \[\epsilon(G)\le \epsilon(G/N)-\frac{1-\epsilon(N)}{[G:N]}.\] In particular, $\epsilon(G)<\epsilon(G/N)$ whenever $N\ne 1$.
	\end{lemma}
	\begin{proof} Since the size of every right coset $\mathcal{C}$ of $N$ in $G$ are equal, so \begin{align}\label{eq1}
			\epsilon(G) &= \frac{1}{[G:N]|N|}\sum_{\substack{x\in \mathcal{C}, \\ \mathcal{C}\in G/N}} \frac{1}{o(x)}\nonumber \\ 
			&= \frac{1}{[G:N]}\biggl(1+ \frac{1}{|N|}\sum_{\substack{x\in \mathcal{C}, \\ \mathcal{C}\ne N}}\frac{1}{o(x)}\biggr)-\frac{1-\epsilon(N)}{[G:N]}.
		\end{align}
		For any $x\in \mathcal{C}$, note that $o(\mathcal{C})$ divides $o(x)$, thus equation (\ref{eq1}) reduces to
		\begin{align}\label{eqn}
			\epsilon(G) & \le \frac{1}{[G:N]}\biggl(1+\frac{|\mathcal{C}|}{|N|}\sum_{\mathcal{C}\ne N}\frac{1}{o(\mathcal{C})}\biggr)-\frac{1-\epsilon(N)}{[G:N]}\nonumber\\ &=\epsilon(G/N)-\frac{1-\epsilon(N)}{[G:N]}.
		\end{align} 
		This establishes the inequality.\par For the particular case, note that for any $x\in N$ and $x\ne 1$, $o(x)\ge 2$ and 
		\begin{align*}
			\epsilon(N)\le \frac{1}{|N|}\biggl(1+\sum_{1\ne x\in N}\frac{1}{o(x)}\biggr)\le \frac{1}{|N|}\biggl(1+ \frac{|N|-1}{2}\biggr).
		\end{align*}
		Therefore, 
		\begin{align}\label{eq2}
			\epsilon(N)\le \frac{1}{2}+ \frac{1}{2|N|}.
		\end{align}
		If $N\ne 1$, then from equation (\ref{eq2}), it follows that $1-\epsilon(N)>0$. Thus, from equation (\ref{eqn}) we obtain the desired inequality:
		\[\epsilon(G)<\epsilon(G/N).\] 
	\end{proof}
	\begin{lemma}\label{lemma2}
		For a finite group $G$ and $j=2,3$, let \[a_j(G)=\frac{|\{x\in G\mid x^j=1\}|}{|G|}.\] Then \[\epsilon(G)\le \frac{1}{4}+\frac{a_2(G)}{4}+\frac{a_3(G)}{12}+\frac{5}{12|G|}.\]
	\end{lemma}
	\begin{proof}
		If $|G|=n$, then $i_2(G)=na_2(G)-1$ and $i_3(G)=na_3(G)-1$. Thus, the remaining $n-1-i_2(G)-i_3(G)$ elements of $G$ has order at least 4. So,
		\begin{align*}
			n\cdot \epsilon(G) & = 1+ \sum_{o(x)=2}\frac{1}{o(x)}+\sum_{ o(x)=3}\frac{1}{o(x)}+ \sum_{o(x)\ge 4}\frac{1}{o(x)}\\
			&\le 1+ \frac{na_2(G)-1}{2}+ \frac{na_3(G)-1}{3}+\frac{(n-1)-i_2(G)-i_3(G)}{4}\\
			& = \frac{n}{4}+\frac{na_2(G)}{4}+\frac{na_3(G)}{12}+\frac{5}{12}.	\end{align*}
		Hence \[\epsilon(G)\le \frac{1}{4}+\frac{a_2(G)}{4}+\frac{a_3(G)}{12}+\frac{5}{12|G|}.\]
	\end{proof}
	\begin{lemma}\label{lemma3}
		Let $P$ be a subgroup of prime order $p$ in a finite group $G$, then every automorphism $\theta$ of $G$ inverts a fraction of at most \[\frac{1}{p}+\frac{p-1}{p[G:C_G(P)]}\] many elements of $G$. 
	\end{lemma}
	\begin{proof}
		For a fixed automorphism $\theta$ of $G$, denote the set $\{x\in G\mid \theta(x)=x^{-1}\}$ by $S(\theta)$ and the ratio $|\frac{S(\theta)|}{|G|}$ by $r(G,\theta)$. If $r(G,\theta)\le \frac{1}{p}$, then the inequality is obviously true. So suppose that $r(G,\theta)>\frac{1}{p}$, then there is a coset $\mathcal{C}$ of $P$ in $G$ containing at least two elements that are inverted by $\theta$. If $x$ is one such element, then $\mathcal{C}=Px$, the other such element is $ux$, where $1\ne u\in P$. \par For $y\in G$, the automorphism $\theta':G\to G$ given by $\theta'(y)=x\theta(y)x^{-1}$ is related to $\theta$ as: \[ \theta(yx)=(yx)^{-1}\iff \theta'(y)=y^{-1}.\] Thus, the right multiplication by $x^{-1}$ is a bijection between $S(\theta)$ and $S(\theta')$. Therefore, $r(G,\theta)=r(G, \theta')$. In particular, as $ux\in S(\theta)$, so $u\in S(\theta')$. Since $u$ is a non-trivial element of $P$, so $P=\bigl<u\bigr>$, whence $\theta'$ inverts $P$ pointwise. Applying Proposition \ref{prop1}, we get \[[G:C_G(P)]\le \frac{p-1}{p\cdot r(G,\theta')-1}.\]
		Since $p\cdot r(G,\theta)-1>0$, we get the desired inequality.
	\end{proof}
	\begin{theorem}\label{theoremimp}
		Let $G$ be a finite non-solvable group. Then $\epsilon(G)\le \frac{599}{1800}$, and equality holds if and only if $G\cong A_5$.
	\end{theorem}
	\begin{proof}
		Let $G$ be a finite non-solvable group and $R$ be the solvable radical of $G$, that is the largest solvable normal subgroup of $G$. Then the quotient $G/R$ is non-solvable and has a trivial solvable radical. In the light of Lemma \ref{lemma1}, it is sufficient to prove the theorem for a non-solvable group with trivial solvable radical. So assume that the solvable radical of $G$ is trivial. Applying Proposition \ref{prop2}, we get $a_3(G)\le \frac{7}{20},$ thus by Lemma \ref{lemma2},  \begin{align}\label{eq3}
			\epsilon(G)\le \frac{1}{4}+\frac{a_2(G)}{4}+\frac{7}{240}+\frac{5}{12|G|}.
		\end{align} 
		Since $G$ is finite and non-solvable, every composition series of $G$ has a non-abelian composition factor. Suppose a prime $p\ge 7$ divides the order of a non-abelian composition factor of $G$, then the factor is neither a $p$-group, nor a group of order relatively prime to $p$. Hence $G$ is non-$p$-solvable. Let $T(G)=\sum_{\chi\in \text{Irr}(G)}\chi(1)$, then from equation (\ref{eq4}), it follows that $a_2(G)\le \frac{T(G)}{|G|}.$ Proposition \ref{prop3} implies $\frac{T(G)}{|G|}$ is bounded above by the largest of $\frac{1}{p-1}$, $\frac{1}{g_1(p)}$ and $\frac{1}{g_2(p)}$. At $p=7$, $\frac{T(G)}{|G|}\le \frac{6}{35}$ and for $p\ge 11$, it follows that $g_1(p)$ and $g_2(p)$ are greater than $p-2$. Therefore, for $p\ge 7$, $a_2(G)\le \frac{6}{35}$. By Burnside's $p^aq^b$ theorem, $|G|\ge 2\cdot 3\cdot 7=42$. Substituting these values in equation (\ref{eq3}), we get 
		\begin{align*}
			\epsilon(G)\le \frac{1}{4}+\frac{6}{140}+\frac{7}{240}+\frac{5}{504}=\frac{239}{720}<\frac{599}{1800}. 
		\end{align*}
		Now assume that all non-abelian composition factors have prime divisors in $\{2,3,5\}$. Burnside's $p^aq^b$ theorem implies that all three primes divides its order. Thus, applying Proposition \ref{prop4}, we get each non-abelian composition factor of $G$ is isomorphic to  
		\begin{align}\label{eq0}
			A_5,\hspace{0.1cm}A_6,\hspace{0.1cm}\text{or}\hspace{0.1cm}S_4(3)\cong U_4(2).
		\end{align}
		Let $M$ be a minimal normal subgroup of $G$, and $L$ be a minimal non-trivial normal subgroup of $M$. Let $L_1,\dots,L_k$ be the distinct $G$-conjugates of $L$. Since $M\trianglelefteq G$, each $L_i$ is a minimal normal subgroup of $M$. Distinct $L_i,L_j$ intersect trivially, so $[L_i,L_j]\le L_i\cap L_j=1$. Their product is a non-trivial normal subgroup of $G$ contained in $M$, because $G$ permutes the factors by conjugation. Thus, $M=L_1\cdots L_k$. \par
		If $U\trianglelefteq L_i$, then $L_i$ normalizes $U$ and every $L_j$ with $j\ne i$ centralizes $U$. Hence $U\trianglelefteq M$. By minimal normality of $L_i$ in $M$, it follows that $U=1$ or $U=L_i$. Thus, each $L_i$ is simple. The $L_i$ are isomorphic, and if they were abelian, their product $M$ would be an abelian normal subgroup of $G$, contradicting $R=1$. Therefore, each $L_i$ is non-abelian simple and has trivial center. For each $i$, the product $\prod_{j\ne i}L_j$ centralizes $L_i$ and consequently, \[L_i\cap\prod_{j\ne i}L_j\le Z(L_i)=1.\]
		It follows that \(M=L_1\times\cdots\times L_k\).\par
		Now let $S=\text{Soc}(G)$, the socle of $G$. Since the distinct minimal normal subgroups $M_j$ commutes pairwise, so for each $i$, \[M_i\cap\prod_{j\ne i}M_j\le Z(M_i)=1.\] Hence $S=M_1\times\cdots\times M_r$. By the above discussion, each $M_i$ is a direct product of isomorphic non-abelian simple groups, thus $S\cong S_1\times \dots \times S_t,$ where each $S_i$ is non-abelian and simple. Since the composition series 
		\[1\trianglelefteq S_1\trianglelefteq S_1\times S_2\trianglelefteq\dots \trianglelefteq S_1\times \dots \times S_t=S\] of $S$ can be extended to a composition series of $G$, we must have each $S_i$ is isomorphic to one of the three groups listed in equation (\ref{eq0}). The centralizer $C_G(S)$ is normal in $G$ and is trivial. Therefore, conjugation embeds $G$ into $\text{Aut}(S)$ while identifying $S$ with $\text{Inn}(S)$. \par 
		A coset of $S$ with an element whose square is 1 can be written as $Su$, where $u^2=1$. For $s\in S$, \[(su)^2=s(usu^{-1}), \hspace{0.6cm}(su)^2=1\iff usu^{-1}=s^{-1}.\] Thus, the number of elements whose square is 1 in $Su$ is the number of $s\in S$ that are inverted under conjugation by $u$. Let $\alpha\in \text{Aut}(S)$ be the conjugation by $u$ on $S$. Since $\alpha^2=1$, it permutes each simple direct factor $S_i$ in cycles of length 1 or 2. If each factor is fixed by $\alpha$, then $\alpha(s)=s^{-1}$ holds in $S$ exactly when it holds on each direct factor $S_i$. Thus, if $t\ge 2$, by Proposition \ref{prop5}, \[r(S,\alpha)\le \prod_{i=1}^{t} r(S_i,\alpha|_{S_i})\le  \biggl(\frac{4}{15}\biggr)^t\le \biggl(\frac{4}{15}\biggr)^2.\] If $\alpha$ permutes $S_i$ and $S_j$, then the equation $\alpha(s)=s^{-1}$ on the $j^{\text{th}}$ coordinate forces $s_j=\alpha(s_i)^{-1}$. Thus, among $|S_i||S_j|$ possible pairs, at most $|S_i|$ satisfies the equation. As $|S_i|\ge 60$, so \[r(S,\alpha)\le \frac{|S_i|}{|S_i||S_j|}\le \frac{1}{60}<\biggl(\frac{4}{15}\biggr)^2.\] Therefore,
		\begin{align}\label{eqL}
			a_2(G)=\frac{\sum_{\mathcal{C}\in G/S}|\{g\in \mathcal{C}\mid g^2=1\}|}{[G:S]|S|}\le \biggl(\frac{4}{15}\biggr)^2. 
		\end{align}
		Since $|G|\ge 60$, so substituting equation (\ref{eqL}) in equation (\ref{eq3}), we get \[	\epsilon(G)\le \frac{1}{4}+\frac{4}{225}+\frac{7}{240}+\frac{5}{720}=\frac{547}{1800}<\frac{599}{1800}.\] \par 
		If $t=1$, then $S=A_5, A_6$ or $S_4(3)\cong U_4(2)$. So suppose that $S\cong A_5$, then as $\text{Aut}(S)\cong S_5$, so \[2=[S_5:A_5]=[\text{Aut}(S):S]=[\text{Aut}(S): G]\cdot [G:S].\] This implies $G\cong S_5$ or $A_5$. Note that $\epsilon(S_5)=\frac{179}{600}<\frac{599}{1800}\hspace{0.2cm}\text{and}\hspace{0.2cm}\epsilon(A_5)=\frac{599}{1800}$. 
		For $G=S\cong A_6$, $\epsilon(G)=\frac{761}{2700}<\frac{599}{1800}$. Now let $S\cong A_6$ with $S$ properly contained in $G$ or $S\cong S_4(3)$. In the first case, $|G|\ge 2|A_6|=720$. A 5-cycle generates a self-centralizing Sylow $5$-subgroup of $A_6$. In the second case, $|S_4(3)|=25920$ and the ATLAS \cite{atlas} gives order 5 centralizer for an element of class $5A$. This produces a self-centralizing Sylow $5$-subgroup of $S_4(3)$. In both the cases, $2|S|\ge 720$ and there is a Sylow $5$-subgroup $P$ of $S$ with $C_S(P)=P$, so that $[S:C_S(P)]\ge 72.$ \par 
		By Lemma \ref{lemma3}, an automorphism of $S$ inverts a fraction of at most \[\frac{1}{5}+\frac{4}{5[S:C_S(P)]}\le \frac{1}{5}+\frac{4}{5\cdot72}=\frac{19}{90}\] of its elements. It follows that $a_2(G)\le \frac{19}{90}.$ Now equation (\ref{eq3}) implies 
		\[\epsilon(G)\le \frac{1}{4}+\frac{19}{360}+\frac{7}{240}+\frac{5}{8640}=\frac{2873}{8640}<\frac{599}{1800}.\] 
		The only case of equality for a non-solvable finite group with trivial solvable radical is $A_5$. If $R\ne 1$, then by Lemma \ref{lemma1}, $\epsilon(G)<\epsilon(G/R)\le \frac{599}{1800}$. So equality holds if and only if $G\cong A_5$.
	\end{proof}
	\section{Groups whose order \\is divisible by $7$ or $11$}
	In this section, we determine the structure of quotient with least order divisible by a prime $p\ge 5$ of a finite solvable group. This will be useful in characterizing finite solvable groups $G$, with largest prime divisor of $|G|$ being $7$ or $11$. \par 
	We essentially need the following lemmas. 
	\begin{lemma}[Burness, Guralnick, Moret{\'o} and Navarro \cite{guralnick}]\label{lemma4}
		Let $G$ be a finite group, let $x,y\in G$ and let $K \le G$ be a subgroup normalized by $x$ and $y$. If
		$Kx = Ky$ and $|K|$ is co-prime with $o(x)o(y)$, then $x$ and $y$ are $K$-conjugate.
	\end{lemma}
	\begin{lemma}\label{lemma6}
		Let $A\trianglelefteq G$ be a non-trivial elementary abelian $p$-group and $h\in G/A$ has order $m$ with $\gcd(m,p)=1$. Let $d$ be the dimension of the subspace of $A$ fixed by the conjugation action of $h$ over $\mathbb{F}_p$. Then the mean of $\frac{1}{o(x)}$ over the coset corresponding to $h$ is \[\frac{1}{m}\biggl(\frac{1}{p}+\biggl\{1-\frac{1}{p}\biggr\}p^{-d}\biggr).\]
	\end{lemma}
	\begin{proof}
		Let $h=Ax$, for some $x\in G$. Since $A$ is normal in $G$ and is abelian, it defines an action of $G/A$ on $A$, that is $h\cdot a=xax^{-1},$ $C_A(x)$ is the subspace of $A$ that is fixed by $h$. Suppose $Ay=h$, for some $y\in G$, then $y^m\in A$ and therefore, $y^{mp}=1$. By the Chinese remainder theorem choose $n\ge 0$ such that $n\equiv 1\ (\text{mod}\ m)$ and  $n\equiv 0\ (\text{mod}\ p)$. So that $Ay^n=h^n=h$. As $p$ divides $n$, so $(y^n)^m=1$ and therefore, $o(y^n)$ divides $m$, while $o(Ax)=m$ implies $m$ divides $o(y^n)$. So without loss of generality, let $o(x)=m$.\par 
		It now follows from Lemma \ref{lemma4} that all elements of order $m$ in $Ax$ are precisely the $A$-conjugates of $x$. In fact it is the orbit $\mathcal{O}_x$ of $x$ under the action of $A$ on $Ax$ by conjugation. By the orbit-stabilizer theorem, \[|\mathcal{O}_x|=[A:C_A(x)]=\frac{|A|}{p^d}.\] Now note that the remaining $|A|-\frac{|A|}{p^d}$ elements of $Ax$ has order $mp$. So \[\frac{1}{|A|}\sum_{g\in Ax}\frac{1}{o(g)}=\frac{1}{m}\biggl(\frac{1}{p}+\biggl\{1-\frac{1}{p}\biggr\}p^{-d}\biggr).\] 
		In particular, if $h$ acts trivially on $A$, then $|A|=p^d$ and \[\epsilon(A)=\frac{1}{|A|}\biggl(1+\frac{|A|-1}{p}\biggr)=\frac{1}{p}+\biggl\{1-\frac{1}{p}\biggr\}p^{-d}.\] 
		Moreover, if $d\ge 1$, then \[\frac{1}{m}\biggl(\frac{1}{p}+\biggl\{1-\frac{1}{p}\biggr\}p^{-d}\biggr)\le \frac{1}{m}\biggl(\frac{1}{p}+\biggl\{1-\frac{1}{p}\biggr\}\frac{1}{p}\biggr)=\frac{2p-1}{mp^2},\] and equality holds exactly when $d=1$.
	\end{proof}
	\begin{lemma}[Isaacs \cite{isaacs2008finite}]\label{lemma5}
		Let $M$ be a solvable minimal normal subgroup of an arbitrary group $G$. Then $M$ is abelian, and if $M$ is finite, it is an elementary abelian $p$-group for some prime $p$.
	\end{lemma}
	In the following theorem $\text{IBr}(G)$ denotes the set of irreducible Brauer characters of $G$ and $p$ is a prime.
	\begin{theorem}[Isaacs \cite{character}]\label{brauercharacter}
		Suppose $p\nmid |G|$. Then $\operatorname{IBr}(G)=\operatorname{Irr}(G)$.
	\end{theorem}
	\begin{theorem}\label{theorem3.4}
		Let $G$ be a finite solvable group with $\epsilon(G)\ge \frac{599}{1800}$ and a prime $p\ge 5$ divides $|G|$. A quotient of least order divisible by $p$ is one of $C_5$, $C_5\rtimes C_4$ with faithful action, $D_{10}$, $D_{14}$ and $D_{22}$. In particular, no primes $p\ge 13$ divides $|G|$.
	\end{theorem}
	\begin{proof}
		Let $Q$ be such a quotient of $G$. Let $V$ be a minimal normal subgroup of $Q$ so, by minimality of $Q$, $p$ does not divide $|Q/V|$. By Lemma \ref{lemma5}, $V$ is an elementary abelian $p$-group and by Schur-Zassenhaus theorem, $Q=V\rtimes H$, where $H\cong Q/V$. Note that the action $\rho$ of $H$ on $V$ is irreducible. Indeed, if $W$ is a $H$-invariant subspace of $V$, then $V,H\le N_Q(W)$, and therefore, $W$ is normal in $Q$. Minimality of $V$ implies $W=0$ or $V$. \par 
		Note that $\text{ker}(\rho)=C_H(V)$, is normal in $Q$ and intersects $V$ trivially. Thus, the projection map $Q\to Q/\text{ker}(\rho)$ restricted to $V$ is injective and in particular, $p$ divides $|Q/\text{ker}(\rho)|$. Thus, $\text{ker}(\rho)=1$ and $\rho$ is faithful, so $H$ can be identified as a subgroup of $GL_{\mathbb{F}_p}(V)$.\par 
		If $d=\text{dim}(V)\ge 2$, then 
		\begin{align}\label{equation8}
			\epsilon(V)=\frac{1}{|V|}\sum_{x\in V}\frac{1}{o(x)}\le
			\frac{1}{|V|}\biggl(1+\frac{|V|-1}{5}\biggr) \le \frac{29}{125}< \frac{1}{4}.
		\end{align} 
		Suppose first that $-I\in \rho(H)$ with $\rho(z)=-I$, for some $z\in H$. We calculate the mean of $\frac{1}{o(x)}$ over cosets of $V$. For $h\in H$, we call $M(h)$ to be the average of $\frac{1}{o(x)}$ over the coset $Vh$, that is \[M(h)=\frac{1}{|V|}\sum_{x\in Vh}\frac{1}{o(x)}.\]
		\begin{enumerate}
			\item For the pair $\{1,z\}$, $M(1)=\epsilon(V)$ and every element of the coset $Vz$ has order exactly 2. Therefore, $M(1)+M(z)\le \epsilon(V)+\frac{1}{2}.$
			\item For the pair $\{h,zh\}$ where $h$ is a non-trivial element of odd order, $z$ and $h$ commutes and $o(zh)=2\cdot o(h)$. Since $o(h)\ge 3$, \[M(h)+M(zh)\le \frac{1}{o(h)}+\frac{1}{2\cdot o(h)}\le \frac{1}{2}.\]
			\item For the pair $\{h,zh\}$, where $h$ is an involution other than $z$, we note that $zh$ is also an involution. Let $A$ be the matrix of $\rho(h)$ or $\rho(zh)$, then certainly $A\ne -I$. So there exists a non-zero vector $v\in V$ such that $(A+I)v\ne 0$ and since $A^2=I$, so $A$ fixes the vector. By Lemma \ref{lemma6}, \[M(h), M(zh)\le \frac{2p-1}{2\cdot p^2}.\]
			Note that $ \frac{2p-1}{2\cdot p^2}$ is strictly decreasing in $p$, so the maximum occurs at $p=5$. This implies $M(h),M(zh)\le \frac{9}{50}$ and $M(h)+M(zh)\le \frac{9}{25}< \frac{1}{2}$.
			\item Any other remaining pair $\{h,zh\}$ has order at least 4, so $M(h)+M(zh)\le \frac{1}{2}$. 
		\end{enumerate}
		Note that $|H|\ne 2$, else $H=\{1,z\}$, so for a non-zero $v\in V$ the subspace $\mathbb{F}_pv$ is $H$-invariant. This contradicts the fact that $H$ acts irreducibly on $V$. Since $z\in H$, so $|H|\ge 4$ and hence 
		\begin{align}\label{equation9}
			\epsilon(Q)=\frac{1}{|H|}\sum_{h\in H}M(h) & \le \frac{1}{|H|}\biggl(\epsilon(V)+\frac{1}{2}+\biggl\{\frac{|H|}{2} -1\biggr\}\frac{1}{2}\biggr)
		\end{align}
		Substituting equation (\ref{equation8}) in equation (\ref{equation9}) and as $|H|\ge 4$, we get
		\[\epsilon(Q)\le \frac{1}{4}+\frac{29}{500}< \frac{599}{1800}, \]
		a contradiction.\par 
		If $-I\notin \rho(H)$, then the only coset $Vh$ with $M(h)>\frac{599}{1800}$ are those with $o(h)=3$ where $h$ fixes only the zero vector of $V$. By Lemma \ref{lemma6}, in this case $M(h)=\frac{1}{3}$. For any other cosets, the mean is at most $\frac{1}{4}$. Now consider \[\lambda=\frac{|\{h\in H\mid o(h)=3\hspace{0.1cm}\text{and}\hspace{0.1cm} C_V(h)=\{0\}\}|}{|H|},\]
		then $\lambda|H|$ cosets have mean $\frac{1}{3}$ and the remaining $(1-\lambda)|H|$ cosets have mean at most $\frac{1}{4}$. Consequently,
		\begin{align}\label{equation10}
			\epsilon(Q)\le \frac{\lambda}{3}+\frac{1-\lambda}{4}.
		\end{align}
		Let $\overline{\rho}$ be the $\overline{\mathbb F}_p$-representation of $H$ on $\overline{\mathbb F}_p\otimes_{\mathbb F_p}V$ obtained from $\rho$ by extending scalars to $\overline{\mathbb F}_p$ and $\chi$ be the Brauer character of $H$ afforded by $\overline{\rho}$. Since $p$ does not divide $|H|$, by Theorem \ref{brauercharacter}, $\text{IBr}(H)=\text{Irr}(H)$. Thus, $\chi$, being a sum of elements of $\text{IBr}(H)$ with non-negative integer multiplicities, is an ordinary character of $H$. As $\text{dim}(V)=d\ge2$ and $\rho$ is irreducible, so the subspace $V^H$ of $V$ fixed by $H$ is trivial and therefore, $(\overline{\mathbb F}_p\otimes_{\mathbb F_p}V)^H=\overline{\mathbb F}_p\otimes_{\mathbb F_p}V^H=0$. Hence by Maschke's theorem, the trivial character has multiplicity zero in $\chi$, the orthogonality relation of ordinary character implies
		\begin{align}\label{equation11}
			\frac{1}{|H|}\sum_{h\in H}\chi(h)=\bigl<\chi, 1_H\bigr>=0.
		\end{align}
		For any $h\in H$ with $o(h)=3$ and $C_V(h)=\{0\}$, the complex lifts of eigenvalues of $\overline{\rho}(h)$ are the non-trivial cube root of unity. Note that $C_V(h)=\{0\}$ excludes 1 to be an eigenvalue. Since $\text{dim}(V)=d$, so $\Re(\chi(h))=-d/2$ for $o(h)=3$ and $C_V(h)=0$, and is at most $d$ for other elements of $H$. It now follows from equation (\ref{equation11}) that \[0\le \lambda\cdot\biggl(\frac{-d}{2}\biggr)+(1-\lambda)\cdot d\] and therefore, $\lambda \le \frac{2}{3}$. Now equation (\ref{equation10}) implies $\epsilon(Q)\le \frac{11}{36}<\frac{599}{1800}$, a contradiction. This implies $\text{dim}(V)=d=1$.\par 
		Therefore, $V\cong C_p$, $H\cong C_m$ and $Q\cong C_p\rtimes C_m$, with $C_m$ acting faithfully on $C_p$ and $m$ divides $p-1$. If $C_p=\bigl<x\bigr>$, then for any $h\in H$, $(hx^kh^{-1})=(hxh^{-1})^k=x^{a_hk}$, for some $a_h\in \mathbb{F}_p^{\times}$. Thus, $h\in H$ acts on $V\cong C_p$ by multiplication by scalar $a_h$. Faithfulness implies $h=1$ if and only if $a_h=1.$ So by Lemma \ref{lemma6}, for $1\ne h\in H$, it follows that $M(h)=\frac{1}{o(h)}$ and therefore, 
		\begin{align}\label{equation12}
			\epsilon(Q)=\frac{1}{m}\biggl(\frac{2p-1}{p^2}+\sum_{1\ne h\in H}\frac{1}{o(h)}\biggr)
		\end{align}
		If $m\ge 7$, then $H$ has at most one involution and at most two order three elements. So
		\[\sum_{1\ne h\in H}\frac{1}{o(h)}\le \frac{m-1}{4}+\underbrace{\biggl(\frac{1}{2}-\frac{1}{4}\biggr)}_{o(h)=2}+\underbrace{2\biggl(\frac{1}{3}-\frac{1}{4}\biggr)}_{o(h)=3}=\frac{m}{4}+\frac{1}{6}.\]
		Since $p\ge 5$, so $\frac{2p-1}{p^2}\le \frac{9}{25}$ and as $m\ge 7$, so equation (\ref{equation12}) reduces to \[\epsilon(Q)\le \frac{1}{4}+\frac{\frac{9}{25}+\frac{1}{6}}{m}\le \frac{683}{2100}<\frac{599}{1800}.\] \par 
		For $m=1$, $Q\cong C_p$, so $\epsilon(Q)=\frac{2p-1}{p^2}$. For $p\ge 7$, $\epsilon(C_p)\le \frac{13}{49}< \frac{599}{1800}$ and therefore, $Q\cong C_5$. \par For $m=2$, equation (\ref{equation12}) implies \[\epsilon(Q)=\frac{1}{4}+\frac{2p-1}{2p^2},\] which exceeds $\frac{599}{1800}$ exactly for $p=5,7$ and 11. This corresponds to $D_{10}$, $D_{14}$ and $D_{22}$, respectively. For $m=3,5,6$, it follows from equation (\ref{equation12}), that $\epsilon(Q)$ is bounded above by $\frac{137}{441}$, $\frac{29}{125}$ and $\frac{93}{300}$, respectively and each of these values are strictly below $ \frac{599}{1800}$.\par 
		For $m=4$, equation (\ref{equation12}) reduces to 
		\[\epsilon(Q)=\frac{1}{4}+\frac{2p-1}{4p^2}.\] So the only possibility for $Q$ in this case is $C_5\rtimes C_4$ with faithful action.
	\end{proof}
	\begin{corollary}\label{corr}
		If $G$ is a solvable group, $5$ divides $|G|$ and $\epsilon(G)\ge \frac{599}{1800}$. Then $G\cong C_5$, $G\cong C_5\rtimes C_4$ with faithful action, or $G$ maps onto $D_{10}$.
	\end{corollary}
	\begin{proof}
		Let $Q=G/N$ be the quotient of least order divisible by 5. Theorem \ref{theorem3.4} gives three possibilities: $Q\cong C_5$, $Q\cong C_5\rtimes C_4$ or $Q\cong D_{10}$. If $Q\cong D_{10}$, then clearly, $G$ maps onto $D_{10}$. For the first two possibilities, we show that $N=1$. Suppose $N\ne 1$, then every non-trivial element of $N$ has order at least 2, so
		\[\epsilon(N)\le \frac{1}{|N|}\biggl(1+\frac{|N|-1}{2}\biggr)=\frac{1}{2}+\frac{1}{2|N|}\le \frac{3}{4}.\] By Lemma \ref{lemma1}, 
		\[\epsilon(G)\le \epsilon(Q)-\frac{1-\epsilon(N)}{|Q|}\le \epsilon(Q)-\frac{1}{4|Q|}.\]
		If $Q\cong C_5$, then $\epsilon(Q)=\frac{9}{25}$ and therefore, $\epsilon(G)\le \frac{31}{100}<\frac{599}{1800}$. \par Now, if $Q\cong C_5\rtimes C_4$ with faithful action, the three non-trivial element of the complement has order 4,2,4. So by Lemma \ref{lemma6}, the corresponding coset mean is $\frac{1}{4}$, $\frac{1}{2}$ and $\frac{1}{4}$, respectively. So \[\epsilon(Q)=\frac{1}{4}\biggl(\frac{9}{25}+\frac{1}{4}+\frac{1}{2}+\frac{1}{4}\biggr)=\frac{17}{50}.\] Since $|Q|=20$, \[\epsilon(G)\le \epsilon(Q)-\frac{1}{4|Q|}= \frac{17}{50}-\frac{1}{80}=\frac{131}{400}<\frac{599}{1800}. \] so both cases contradict the hypothesis and consequently $N=1$.
	\end{proof}
	Note that Theorem \ref{theorem3.4} and Corollary \ref{corr} remain valid with $\frac{599}{1800}$ replaced by $\frac{33}{100}$.
	\begin{theorem}\label{theorem3.6}
		Let $G$ be a finite group with $\epsilon(G)>\frac{599}{1800}$. If $7$ divides $|G|$, then $G\cong D_{14}\times C_2^k$ for $0\le k\le 2$, and if $11$ divides $|G|$, then $G\cong D_{22}$.
	\end{theorem}
	\begin{proof}
		By Theorem \ref{theoremimp}, $G$ is solvable. Let $p\in \{7,11\}$ divides $|G|$, then Theorem \ref{theorem3.4} implies that $G$ has a quotient isomorphic to $D_{2p}$. For $N$ to be the kernel of the quotient map $G\to D_{2p}$, choose a chief series of $G$ through $N$, so that \[1=N_0<N_1<\dots\ < N_t=N\] is a segment of it. The quotient map $G/N_{i-1}\to G/N_i$ has kernel $N_i/N_{i-1}$ which is minimal non-trivial normal subgroup of $G/N_{i-1}$. Lemma \ref{lemma5} implies that $N_i/N_{i-1}$ is elementary abelian. We start with $G/N_t\cong D_{2p}$ and proceed by induction through $G/N_{t-1}, G/N_{t-2}, \dots,$ $G/N_0=G$. At a certain stage let $Q=G/N_i$ and $Y=G/N_{i-1}$ and the induction hypothesis is $Q\cong D_{2p}\times C_2^k, \hspace{0.2cm} k\in \mathbb{N}$. Note that it holds at initial stage with $k=0$. We show that $Y$ also has the same form with possibly different value of $k$. If $R$ corresponds to the rotation subgroup of $D_{2p}$ in $Q$ and $J=R\times E\cong R\times C_2^k$, then $2^k\cdot p$ elements of $Q \setminus J$ are all involution and comprises half of all elements in $Q$. Since $\epsilon$ is multiplicative on direct products of groups of coprime order, so 
		\begin{align}\label{eq13}
			\epsilon(Q)=\frac{1}{4}+\frac{1}{2}\epsilon(C_p)\epsilon(C_2^k).
		\end{align}
		Note that $\epsilon(C_p)=\frac{2p-1}{p^2}$ and $\epsilon(C_2^k)=\frac{1}{2} + \frac{1}{2^{k+1}}$, so $\epsilon(Q)$ decreases with respect to $k$. So for $p=7$, $\epsilon(Q)> \frac{599}{1800}$ only when $k=0,1,2$ and for $p=11$, this happens only for $k=0$.\par 
		Let $\pi:Y\to Q$ be the natural map with $V=\text{ker}(\pi)$ be the non-trivial elementary abelian kernel of exponent $q$. For any $h\in Q$, conjugation by a lift of $h$ is an automorphism of $V$. Note that this automorphism depends only on $h$ as any two lifts differ by an element of $V$. Thus, it defines a homomorphism $\rho:Q\to \text{Aut}(V)$. For each $h\in Q$, if $x_h$ is a lift of $h$, then $o(h)$ divides $o(x)$, for all $x\in Vx_h.$ 
		\[M(h)=\frac{1}{|V|}\sum_{x\in Vx_h}\frac{1}{o(x)}\le \frac{1}{o(h)}.\] Moreover, note that 
		\begin{align}\label{eq14}
			\epsilon(Q)-\epsilon(Y)=\frac{1}{|Q|}\sum_{h\in Q}\biggl(\frac{1}{o(h)}-M(h)\biggr),
		\end{align}
		and in particular, if a fraction $\eta$ of cosets loses at least $\delta$ from its reciprocal order then $\epsilon(Y)\le \epsilon(Q)\ -\eta\delta$.\par 
		For if $x\in Q\setminus J$ lies in a fiber of $\rho$, then $Q\setminus J=xJ$. So all reflections can be written uniquely as $xj$ for some $j\in J$. As $\rho(xj)=\rho(x)\rho(j)$, so the action of $xj$ and $x$ is same whenever $\rho(j)=I$, that is whenever $j\in J\cap \text{ker}(\rho)$. Therefore, the fraction of reflection in a same fiber is \begin{align}\label{fibercount}
			\frac{|J\cap \text{ker}(\rho)|}{|J|}=\frac{1}{[J:J\cap \text{ker}(\rho)]},
		\end{align} and therefore, a fiber of $\rho$ intersects the coset $Q\setminus J$ at either the whole coset, or a set of at most half its size, or the empty set. \par 
		We now claim that $q=2$. On the contrary assume that $q$ is odd. For $h\in Q\setminus J$, the automorphism $\rho(h)$ satisfies $\rho(h)^2=I$. If $\rho(h)\ne -I$, then there is a non-zero vector $v\in V$ such that $(\rho(h)+I)v\ne 0$ is a fixed point of $\rho(h)$. Therefore, Lemma \ref{lemma6} implies \[M(h)\le \frac{1}{2}\biggl(\frac{1}{q}+\biggl\{1-\frac{1}{q}\biggr\}q^{-1}\biggr)=\frac{2q-1}{2q^2}\le \frac{5}{18}.\] If a reflection does not act by $-I$, then equation (\ref{fibercount}) applied to $-I$ implies that at least half of reflections acts differently from $-I$. Since reflections constitutes half of $Q$, thus by equation (\ref{eq14}), \[\epsilon(Q)-\epsilon(Y)\ge \frac{1}{4}\cdot \biggl(\frac{1}{2}-\frac{5}{18}\biggr)=\frac{1}{18}.\] Now equation (\ref{eq13}) implies $\epsilon(Q)\le \frac{75}{196}$ as $\epsilon(C_2^k)\le 1$. Therefore, \[\epsilon(Y)\le \epsilon(Q)-\frac{1}{18}\le \frac{75}{196}-\frac{1}{18}<\frac{599}{1800},\] which is not possible, so each $h\in Q\setminus J$ acts by $-I$. Since for every $j\in J$, we can choose $s\in Q\setminus J$ with $j=s^{-1}(sj)$, so $j$ acts trivially and hence $V$ is central in $\pi^{-1}(J)$. \par 
		The group $\pi^{-1}(R)$ is abelian since $\pi^{-1}(R)/V\cong C_p$ and $V\le Z(\pi^{-1}(R))$. In fact if $a$ lifts a generator of $\pi^{-1}(R)/V$, then $\pi^{-1}(R)=\bigl<a,V\bigr>$. In $\pi^{-1}(E)$, Schur-Zassenhaus theorem gives a complement $E_1\cong E$ to $V$. For $u\in \pi^{-1}(R)$ and $e\in E_1$, $[u,e]\in V$ as $\pi(u)$ and $\pi(e)$ commutes. Since $V$ is central in $\pi^{-1}(J)$, thus $[u,e]^2=[u,e^2]=1$ and $q$ being odd implies $[u,e]=1$. Since $R\cap E=1$ and $V\cap E_1=1$, so $\pi^{-1}(R)\cap E_1=1$. Therefore, observe that the product $\pi^{-1}(R)\times E_1=\pi^{-1}(J)$ and by Lemma \ref{lemma1}, $\epsilon(\pi^{-1}(J))\le \epsilon(\pi^{-1}(R))$. The other half of $Y$ maps to reflections of $Q$, so 
		\begin{align}\label{eq15}
			\epsilon(Y)\le \frac{1}{4}+ \frac{1}{2}\epsilon(\pi^{-1}(R)).
		\end{align}
		\par If $q=p$, then $\pi^{-1}(R)$ is a $p$-group of order at least $p^2$ and as $p\ge 7$ so \[\epsilon(\pi^{-1}(R))\le \frac{1}{|\pi^{-1}(R)|}\biggl(1+\frac{|\pi^{-1}(R)|-1}{p}\biggr)\le\frac{1}{p}+\frac{1}{p^2}-\frac{1}{p^3}\le \frac{55}{343}.\]
		If $q\ne p$, then $\pi^{-1}(R)=V\times P_0$, where $P_0\cong C_p$ is a Sylow $p$-subgroup of $\pi^{-1}(R)$. Therefore, 
		\begin{align*}
			\epsilon(\pi^{-1}(R))=\epsilon(V)\epsilon(P_0) & \le \frac{1}{|V|}\biggl(1+\frac{|V|-1}{q}\biggr)\cdot\frac{2p-1}{p^2}\\ & \le \biggl(\frac{q-1}{q^2}+\frac{1}{q}\biggr)\cdot \frac{2p-1}{p^2} \le \frac{5}{9}\cdot \frac{13}{49}< \frac{55}{343}.
		\end{align*}
		So in either case, equation (\ref{eq15}) implies $\epsilon(Y)\le \frac{453}{1372}<\frac{599}{1800}$. This excludes all odd possibilities for $q$, so $q=2$.\par
		Let $h\in Q\setminus J$ and $x$ be a lift of $h$ under $\pi$. Since $h^2=1$, so $x^2\in V$ and therefore, multiplication in $Y$ gives $(vx)^2=v(xvx^{-1})x^2$. Thus, the lift of $h$ of order 2 corresponds to the solution of $(\rho(h)+I)v=-x^2$. If $\rho(h)\ne I$, then $\rho(h)+I\ne 0$. So the solution set of $(I+\rho(h))v=-x^2$ is either empty or is a coset of $\text{ker}(\rho(h)+I)$, which is proper in $V$. Thus, at most half of the lifts of $h$ are involutions and all other has order at least 4, and hence \[M(h)\le \frac{1}{2}\cdot 
		\frac{1}{2}+\frac{1}{2}\cdot \frac{1}{4}=\frac{3}{8}.\] Now if $k=0$, then all reflections of $Q$ are conjugates. So if a reflection acts on $V$ non-trivially, then all other also acts non-trivially. Thus, equation (\ref{eq14}) implies \[\epsilon(Q)-\epsilon(Y)\ge \frac{p}{2p}\biggl(\frac{1}{2}-\frac{3}{8}\biggr)=\frac{1}{16}\] and as $\epsilon(Q)\le \frac{75}{196}$, so $\epsilon(Y)\le \frac{251}{784}<\frac{599}{1800}$. If $k\ge 1$ and a reflection of $Q$ acts non-trivially on $V$, then equation (\ref{fibercount}) applied to $I$ implies that at least half of reflections act non-trivially. So \[\epsilon(Q)-\epsilon(Y)\ge \frac{1}{4}\cdot \biggl(\frac{1}{2}-\frac{3}{8}\biggr)=\frac{1}{32},\] thus equation (\ref{eq13}) and (\ref{eq14}) implies \[\epsilon(Y)\le \frac{1}{4}+\frac{1}{2}\cdot\frac{13}{49}\cdot\frac{3}{4}-\frac{1}{32}=\frac{499}{1568}<\frac{599}{1800}.\] So all reflections of $Q$ act trivially on $V$, that is $\rho(h)=I$ for all $h\in Q\setminus J$. Since product of reflections of $Q$ generates $Q$, therefore $V\le Z(Y)$. So for $h\in Q\setminus J$ and $\pi(x)=h$, the coset $Vx$ consists entirely of involutions or has none. Note that in $Q$, there is one class of $p$ reflections for each fixed $e\in E$. If $h$ and $h'$ are conjugates in $Q$, then for $g\in Q$, $h'=ghg^{-1}$. Let $t\in Y $ be such that $\pi(t)=g$, then the map $y\mapsto tyt^{-1}$ is a bijection between $\pi^{-1}(h)$ and $\pi^{-1}(h')$ that preserves the element orders. Thus, if fiber of $h$ has no involution, then fiber of any conjugate of $h$ also contains none. So if a coset over a reflection contains no involution, then at least $p$ cosets have no involutions, the mean over these cosets is at most $\frac{1}{4}$. Thus, \[\epsilon(Q)-\epsilon(Y)\ge \frac{p}{|Q|}\cdot \biggl(\frac{1}{2}-\frac{1}{4}\biggr).\] So from equation (\ref{eq13}) it follows that \begin{align}\label{eq16}
			\epsilon(Y)\le \frac{1}{4}+\frac{1}{2}\biggl(\frac{2p-1}{p^2}\biggr)\biggl(\frac{1}{2}+\frac{1}{2^{k+1}}\biggr)-\frac{1}{2^{k+3}}.
		\end{align}
		In the light of equation (\ref{eq16}), $\epsilon(Y)<\frac{599}{1800}$ for the possible pairs $(p,k)=(7,0),(7,1),(7,2)$ and $(11,0)$, which is a contradiction. Thus, every element of $Y$ that maps to a reflection under $\pi$ is an involution. \par 
		Let $P\cong C_p$ be the unique Sylow $p$-subgroup of the normal abelian subgroup $\pi^{-1}(R)$ of $Y$. Since $P$ is characteristic in $\pi^{-1}(R)$, it is normal in $Y$. The restriction of $\pi$ to $P$ is an isomorphism from $P$ to $R$. If $T$ is a Sylow $2$-subgroup of $Y$, then $P\cap T=1$ and $|P||T|=|Y|$, so $Y=P\rtimes T$. As $V$ is normal $2$-subgroup, $V\le T$ and $\pi(T)$ has order $2^{k+1}$. The $2$-part of $|J|$ is $2^k$, so $\pi(T)$ intersects $Q\setminus J$ non-trivially. Since $P\cong R$, conjugation on $P$ is trivial for elements of $Y$ that maps into $J$ and is inversion otherwise. Thus, $C_T(P)=T\cap \pi^{-1}(J)$ has index 2 in $T$. Also note that every element of $T\setminus C_T(P)$ is an involution. \par 
		For $t\in T\setminus C_T(P)$ and any $u\in C_T(P)$, the element $ut\in T\setminus C_T(P)$, so $(ut)^2=1$. Since $t^2=1$, so $tut^{-1}=u^{-1}$. As conjugation by $t$ acts as an automorphism of $C_T(P)$, so inversion is an automorphism of $C_T(P)$. For $u,w\in C_T(P)$, $u^{-1}w^{-1}=(wu)^{-1}=t(wu)t^{-1}=w^{-1}u^{-1}$, and hence $C_T(P)$ is abelian. \par 
		Since $[T:C_T(P)]=2$, $P\cap C_T(P)\le P\cap T=1$, and as $PC_T(P)\le \pi^{-1}(J)$, so $[Y:PC_T(P)]=2$. As $[Y:\pi^{-1}(J)]=2$, so $\pi^{-1}(J)=PC_T(P)$. As all elements of $Y\setminus \pi^{-1} (J)$ are involutions, so \[\epsilon(Y)=\frac{1}{4}+\frac{1}{2}\epsilon(P)\epsilon(C_T(P)).\] Now, if the exponent of $C_T(P)$ is strictly greater than 2, then it has a quotient isomorphic to $C_4$ and by Lemma \ref{lemma1}, $\epsilon(C_T(P))\le \epsilon(C_4)=\frac{1}{2}$. Hence $\epsilon(Y)\le \frac{31}{98}<\frac{599}{1800}$, a contradiction. Therefore, $C_T(P)$ is an elementary abelian $2$-group. The involution $t$ centralizes $C_T(P)$, so $P\bigl<t\bigr>$ centralizes $C_T(P)$. Note that $T=\bigl<t\bigr>C_T(P)$, so $Y=P\rtimes T=(P\rtimes\bigl< t \bigr>) \times C_T(P)\cong D_{2p}\times C_T(P)$. This completes the induction step. Thus, $G\cong D_{2p}\times C_2^k$ with $k=0,1,2$ for $p=7$ and $k=0$ for $p=11$. 
	\end{proof}
	\section{Realizing $A_5$ using \\harmonic mean of element orders}
	In this section, we prove three propositions, which will be useful in characterizing $A_5$ using $h_m(G)$ in the family of all finite groups.\par 
	Let $G$ be a finite solvable group with $\epsilon(G)>\frac{33}{100}$ and $15$ divides $|G|$. From Theorem \ref{theorem3.4} and Corollary \ref{corr}, it is clear that $D_{10}$ appears as a quotient of $G$. So, if $L\trianglelefteq G$ satisfying $G/L\cong D_{10}$ and \[1=N_0<N_1<\dots <N_s=L\] be a segment of chief series of $G$ containing $L$ then the quotients $G/N_s\cong D_{10}$. Choose $i<s$ such that order of $X=G/N_i$ is divisible by $3$ but no quotients $G/N_k$ with $k>i$ has order divisible by 3. 
	\begin{proposition}\label{pro4.1}
		The quotient group $X$ is isomorphic to $D_{30}$.
	\end{proposition}
	\begin{proof}
		Let $H=G/N_{i+1}$, then $3$ does not divide $|H|$ and as $N_{i+1}\le L$, so $gN_{i+1}\mapsto gN_s$ is a surjective homomorphism from $H$ to $G/L\cong D_{10}$. The map $\psi:X\to H$ with $gN_i\mapsto gN_{i+1}$ has kernel $V=N_{i+1}/N_i$. Since $V$ is minimal normal in the solvable group $G/N_i$, it is elementary abelian by Lemma \ref{lemma5}. Moreover, as $|X|=|V||H|$, $V$ is elementary abelian $3$-group. Applying Schur-Zassenhaus theorem to the normal Hall subgroup $V$ of $X$, we get a complement $T\cong H$, so that $X=V\rtimes T$ and $V\cap T=1$. Henceforth we identify $T$ with $H$.\par 
		Let $\rho:H\to GL(V)$ be the conjugation action with $K=\text{ker}(\rho)$ and let $\pi:H\to D_{10}$ be the quotient map as described above. Suppose $\rho(H)\ne \{I,-I\}$ and let $\beta$ be the proportion of involutions $h\in H$ satisfying $\rho(h)=-I$, that is \[\beta=\frac{|\{h\in H\mid h^2=1\hspace{0.2cm}\text{and}\hspace{0.2cm}\rho(h)=-I\}|}{|H|}\] If $-I\notin \text{Im}(\rho)$, then $\beta=0$. Else $|\text{Im}(\rho)|\ge 4$ and all elements of $H$ mapping to $-I$ under $\rho$ forms a coset of $K$. Therefore, $\beta\le \frac{|K|}{|H|}\le\frac{1}{4}$.\par 
		The four non-trivial rotations of $D_{10}$ have order 5 and their preimage under $\pi$ occupies exactly $\frac{2}{5}$ of $H$. Now if $h\in H$ maps to one of these four rotation of $D_{10}$, then the coset mean is \[\frac{1}{|V|}\sum_{x\in Vh}\frac{1}{o(x)}\le \frac{1}{5}.\] Clearly, if $h\in H$ with $h^2=1$ and $\rho(h)=-I$, then for any $v\in V$, $(vh)^2=1$, so the mean over the coset $Vh$ is $\frac{1}{2}$. For involutions $h\in H$ with $\rho(h)\ne -I$ and any $v\in V$, $(vh)^2=v(hvh^{-1})=(I+\rho(h))v$. The map $\rho(h)+I$ is non-zero and rank-nullity theorem implies \[\frac{|\text{ker}(\rho(h)+I)|}{|V|}\le \frac{1}{3}.\] Note that if $v\in \text{ker}(\rho(h)+I)$, then $vh\in X$ is an involution, else $o(vh)=6$. Thus, if $s$ the fraction of lifts of order 2 in $Vh$, then $s\le \frac{1}{3}$ and the coset mean for a fixed involution $h$ with $\rho(h)\ne -I$ is \[\frac{s}{2} +\frac{1-s}{6}\le \frac{1}{6}+\frac{1}{9}=\frac{5}{18}.\] Since $3$ does not divide $|H|$, all remaining non-trivial element of $H$ has order at least 4. The coset mean in this case is at most $\frac{1}{4}<\frac{5}{18}$. Finally, $\epsilon(V)\le \frac{5}{9}$, so \[\epsilon(X)\le \frac{2}{5}\cdot \frac{1}{5}+\beta\cdot \frac{1}{2}+\biggl(1-\frac{2}{5}-\beta\biggr) \frac{5}{18}+\frac{1}{|H|}\biggl(\frac{5}{9}-\frac{5}{18}\biggr).\] Since $\beta\le \frac{1}{4}$ and $|H|\ge 10$, so $\epsilon(X)\le \frac{33}{100}$, a contradiction. Thus, $\text{Im}(\rho)=\{I,-I\}$ and in particular, $[H:K]=2$. \par 
		For $h\in K$, the action on $V$ is trivial and $3$ does not divide $o(h)$. So by Lemma \ref{lemma6}, the mean over $Vh$ is $\frac{\epsilon(V)}{o(h)}$. Thus, $K$ contributes exactly \begin{align}\label{eq17}
			\frac{1}{|H|}\sum_{h\in K}\frac{\epsilon(V)}{o(h)}=\frac{1}{2}\epsilon(V)\epsilon(K)
		\end{align} 
		to $\epsilon(X)$. Since $K\trianglelefteq H$, so $\pi:H\to D_{10}$ induces a surjective homomorphism from $H/K$ to $D_{10}/\pi(K)$. Thus, $[D_{10}:\pi(K)]=1$ or 2. Suppose first $\pi(K)=D_{10}$, and write $H\setminus K=uK$. The restriction of $\pi$ to $uK$ has 10 fibers of equal size. Indeed, $\pi(uk)=\pi(u)\pi(k)$ and every fiber of $\pi|_K$ has size $|\text{ker}(\pi|_K)|$. Let $M(h)$ denote the mean reciprocal order of the coset $Vh$. For every $h\in uK$, the order of $h$ is even, so $M(h)\le \frac{1}{2}$. If $\pi(h)$ is a non-trivial rotation, then $5$ divides $o(h)$ as well, so $10$ divides $o(h)$ and $M(h)\le \frac{1}{10}$. There are four fibers of the latter kind. Consequently, \[\frac{1}{|K|}\sum_{h\in uK}M(h)\le \frac{6\cdot \frac{1}{2}+4\cdot \frac{1}{10}}{10}=\frac{17}{50}.\] 
		Since $|V|\ge 3$ and $\epsilon(K)\le \epsilon(D_{10})=\frac{43}{100}$ so combining equation (\ref{eq17}), we get \[\epsilon(X)\le \frac{17}{100}+\frac{5}{18}\cdot \frac{43}{100}=\frac{521}{1800}<\frac{33}{100}.\] Hence $[D_{10}:\pi(K)]=2$ and $\pi(K)\cong C_5$ is the rotation subgroup of $D_{10}$.\par 
		Let $M=\text{ker}(\pi|_K)$, so $[K:M]=5$. From the above paragraph, $M(h)\le \frac{1}{2}$ for all $h\in H\setminus K$, so equation (\ref{eq17}) implies 
		\begin{align}\label{eq18}
			\epsilon(X)\le \frac{1}{4}+\frac{1}{2}\cdot\frac{5}{9}\epsilon(K).
		\end{align}
		If $|M|>2$, then $|M|\ge 4$ since $|M|$ divides $|H|$ and $3$ does not divide $|H|$. So $\epsilon(M)\le \frac{5}{8}$ as all non-trivial element of $M$ has order at least 2. Lemma \ref{lemma1} implies \[\epsilon(K)\le \epsilon(K/M)-\frac{1-\epsilon(M)}{[K:M]}\le \frac{57}{200},\] and therefore, equation (\ref{eq18}) implies $\epsilon(X)\le \frac{79}{240}<\frac{33}{100}$, a contradiction. \par 
		If $|M|=2$, conjugation by element of $K$ fixes the unique non-trivial element of $M$, so $M\le Z(K)$. Since $K/M$ is cyclic, so $K$ is abelian and as $|K|=10$, so $K$ is cyclic. Thus, $\epsilon(K)=\epsilon(C_{10})=\frac{27}{100}$. Equation (\ref{eq18}) implies $\epsilon(X)\le \frac{13}{40}<\frac{33}{100}$. These contradictions show that $M=1$ and therefore, $K\cong C_5$.\par 
		Now $[H:K]=2$, so the surjection $\pi$ between $H$ and $D_{10}$ is an isomorphism. Let $t\in H$ corresponds to a reflection of $D_{10}$ under $\pi$, then conjugation by $t$ inverts $K$ and its action on $V$ is $-I$. Also $K$ centralizes $V$ and intersects it trivially, so $X=(V K)\rtimes\bigl<t\bigr>$ with $tat^{-1}=a^{-1}$ for $a\in VK$. Thus, $(at)^2=1$ for all $a\in VK$ and $at\notin VK$, so $o(at)=2$. The coset $(VK)t$ of $VK$ in $X$ contribute $\frac{1}{4}$ to $\epsilon(X)$. Thus, \[\epsilon(X)=\frac{1}{4}+\frac{1}{2}\epsilon(V)\epsilon(K)=\frac{1}{4}+\frac{1}{2}\cdot\frac{9}{25}\epsilon(V).\] So if $|V|\ge 9$, then by Lemma \ref{lemma6}, $\epsilon(V)\le \frac{11}{27}$ and hence $\epsilon(X)\le \frac{97}{300}<\frac{33}{100}$. Therefore, $V\cong C_3$ and $X\cong D_{30}$.
	\end{proof}
	\begin{proposition}\label{pro4.2}
		Let $Y$ have a non-trivial elementary abelian normal subgroup $V$ with $Y/V\cong D_{30}$. Then $\epsilon(Y)\le \frac{33}{100}$.
	\end{proposition}
	\begin{proof}
		Let $Q=Y/V$ and $V$ be an elementary abelian $p$-group. Since $Q\cong D_{30}$, so $Q=\bigl<a,t\bigr>$ with $o(a)=15$, $o(t)=2$ and $tat^{-1}=a^{-1}$. We call $a$, a rotation and $t$, a reflection. Conjugation by a lift of $h\in Q$ by $\pi:Y\to Q$ induces an action $\rho:Q\to GL(V)$. Note that $Q$ is generated by all reflections and $\epsilon(Q)=\frac{7}{20}$. The rotations contribute $\frac{1}{10}$ to $\epsilon(Q)$ and reflections contribute $\frac{1}{4}$. Moreover, any two reflections of $Q$ are conjugate and a rotation can be written as a product of two reflections.\par 
		Suppose $p=2$ and some reflection act non-trivially. Then all reflection also acts non-trivially. For a reflection $h\in Q$, choose $x\in Y$ such that $\pi(x)=h$. Note that $x^2\in V$ and for $v\in V$, $(vx)^2=1$ is equivalent to $(\rho(h)+I)v=-x^2$. The map $\rho(h)$ is non-identity and the solutions of $(\rho(h)+I)v=-x^2$ is either empty or is a coset of $\text{ker}(\rho(h)+I)$, which has size at most $\frac{|V|}{2}$ by rank-nullity theorem. Every solution of this equation gives an involution and all other lifts of $h$ in $Y$ have order at least 4. If $u$ is the fraction of involution lifts in $Vh$, then $u\le \frac{1}{2}$ and the coset mean is $\frac{u}{2}+\frac{1-u}{4}\le \frac{3}{8}$. Thus, \[\epsilon(Y)\le \frac{1}{2}\cdot \frac{3}{8}+\frac{1}{10}=\frac{23}{80}<\frac{33}{100}.\] Still assuming $p=2$, suppose that all reflections of $Q$ acts trivially on $V$, then $V\le Z(Y)$. Note that $\epsilon(V)\le \frac{3}{4}$ and for each rotation $h$, Lemma \ref{lemma6} implies mean over $\pi^{-1}(h)$ is $\frac{\epsilon(V)}{o(h)}$. So over the rotation subgroup, these means give $\frac{\epsilon(V)}{5}$. Thus, fibers of rotation contribute $\frac{\epsilon(V)}{10}$ to $\epsilon(Y)$. It now follows that \[\epsilon(Y)\le \frac{1}{4}+\frac{\epsilon(V)}{10}\le \frac{13}{40}<\frac{33}{100}.\] \par 
		If $p$ is odd and one reflection of $Q$ acts different from $-I$, then every reflection acts differently from $-I$. An action $\rho(h)$ of reflection $h\in Q$ satisfies $\rho(h)^2=I$. Since it is different from $-I$, so it has a non-zero fixed vector. Lemma \ref{lemma6} implies that each reflection coset has a mean at most\[\frac{2p-1}{2p^2}\le \frac{5}{18}.\] Therefore, \[\epsilon(Y)\le\frac{1}{2}\cdot \frac{1}{5}+\frac{1}{2}\cdot \frac{5}{18}=\frac{43}{180}<\frac{33}{100}.\] \par 
		Finally, if $p$ is odd and every reflection act by $-I$, then every rotation acts trivially. Choose $l\in \{3,5\}$ with $l\ne p$ and $B$ be the subgroup of rotation of $Q$ of order $l$. By Lemma \ref{lemma6}, the mean of the coset over $h\in B$ is $\frac{\epsilon(V)}{o(h)}$. Since $\epsilon(V)\le \frac{5}{9}$ and \[\sum_{x\in B}\frac{1}{o(x)}=1+\frac{l-1}{l}\ge \frac{5}{3},\] these cosets give a total decrease of at least \[\frac{(1-\epsilon(V))}{30}\sum_{x\in B}\frac{1}{o(x)}\ge \frac{1}{30}\cdot \frac{4}{9}\cdot \frac{5}{3}=\frac{2}{81}\] from $\epsilon(Q)$. For every $h\in Q\setminus B$, the mean over $\pi^{-1}(h)$ is at most $\frac{1}{o(h)}$. Thus, \[\epsilon(Y)\le \epsilon(Q)-\frac{2}{81}= \frac{7}{20}-\frac{2}{81}<\frac{33}{100}.\] 
	\end{proof}
	\begin{proposition}\label{pro4.3}
		Let $G$ be a finite solvable group with $15$ dividing $ |G|$. Then $\epsilon(G)\le \frac{33}{100}$ or $G\cong D_{30}$.
	\end{proposition}
	\begin{proof}
		Assume $\epsilon(G)>\frac{33}{100}$, then $D_{10}$ appears as a quotient $G/L$ of $G$. Proposition \ref{pro4.1} shows that the first quotient $G/N_i$ in the chosen chief series \[1=N_0<N_1<\dots <N_s=L\] whose order is divisible by 3 is isomorphic to $D_{30}$. If $i>0$, then the kernel $N_i/N_{i-1}$ of the natural map $G/N_{i-1}\to G/N_i$ is a non-trivial elementary abelian normal subgroup of $G/N_{i-1}$, since it is minimal normal in $G/N_{i-1}$. Proposition \ref{pro4.2} implies $\epsilon(G/N_{i-1})\le \frac{33}{100}$ and by Lemma \ref{lemma1}, $\epsilon(G)\le \frac{33}{100}$, a contradiction. Hence $i=0$ and $G\cong D_{30}$.
	\end{proof}
	\begin{corollary}\label{corA5}
		For a finite group $G$, $\epsilon(G)=\frac{599}{1800}=\epsilon(A_5)$ if and only if $G\cong A_5$.
	\end{corollary}
	\begin{proof}
		Let $G$ be solvable and $\epsilon(G)=\frac{599}{1800}$. Note that $o(g)$ divides $e=\exp(G)$ for all $g\in G$, so \[e\cdot|G|\cdot\epsilon(G)=\sum_{g\in G}\frac{e}{o(g)}\in \mathbb{Z}.\] Therefore, $1800$ divides $e\cdot |G|$. Since $e$ divides $|G|$, so all primes that divide $1800$ also divides $|G|$. In particular, $15$ divides $|G|$ and $\epsilon(G)=\frac{599}{1800}>\frac{33}{100}$. So by Proposition \ref{pro4.3}, $G\cong D_{30}$, but $\epsilon(D_{30})=\frac{7}{20}>\frac{599}{1800}$, a contradiction. So $G$ is non-solvable and Theorem \ref{theoremimp} implies $G\cong A_5$. 
	\end{proof}
	\begin{remark}
		The proof of Corollary \ref{corA5} implies that there are no solvable groups with $h_m(G)=h_m(A_5)$. 
	\end{remark}
	\begin{proof}[Proof of Theorem A]
		Follows from Theorem \ref{theoremimp} and Corollary \ref{corA5}.
	\end{proof}
	\section{Groups of order divisible by $5$}
	In this section, we determine the structure of groups $G$ whose order is divisible by $5$ and $\epsilon(G)>\frac{599}{1800}.$ We essentially need the following results.
	\begin{lemma}[Potter \cite{potter}]\label{potterabelian}
		Let $\theta$ be an automorphism of G and suppose that $r(G,\theta)>\frac{3}{4}$. Then $G$	is abelian.
	\end{lemma}
	As with elements of groups, we say that an automorphism $\psi$ of a group $G$ is a $\pi$-automorphism if its order is divisible only by primes in the set $\pi$ and is a $\pi'$-automorphism if its order is divisible by no primes in $\pi$ (see \cite{gorenstein}). The following theorem is due to Burnside.
	\begin{theorem}[\cite{gorenstein}]\label{burnside}
		Let $\psi$ be a $p'$-automorphism of the $p$-group $P$ which induces the identity on $P/\Phi(P)$. Then $\psi$ is the identity automorphism of $P$.
	\end{theorem}
	\begin{theorem}\label{theorem5.3}
		Suppose $G$ maps onto $D_{10}$, the prime divisors of $|G|$ are in $\{2,5\}$ and a Sylow $5$-subgroup of $G$ is normal. Then $\epsilon(G)> \frac{599}{1800}$ if and only if $G$ is isomorphic to one of \[D_{40},\hspace{0.2cm}D_{10}\times C_2^k\hspace{0.2cm}(k\ge 0),\hspace{0.2cm}\operatorname{Dih}(C_5^d)\hspace{0.2cm}(d\ge 2),\hspace{0.2cm}\operatorname{Dih}(C_5^2)\times C_2.\]
	\end{theorem}
	\begin{proof}
		Assume $\epsilon(G)>\frac{599}{1800}$, and $P$ and $T$ be Sylow $5$-subgroup and Sylow $2$-subgroup of $G$, respectively. Since $P$ is normal in $G$, it follows that $G=P\rtimes T$. Under the given surjection $\pi:G\to D_{10}$, $P$ maps onto $C_5$, the rotation subgroup of $D_{10}$ and $T$ maps onto $C_2$, a reflection subgroup. The map $\pi|_P:P\to C_5$ factors through $P/\Phi(P)$ because $\text{ker}(\pi|_P)$ is a maximal subgroup of $P$.
		\begin{figure}[htbp]
			\centering
			\begin{tikzcd}
				P & {C_5} \\
				{P/\Phi(P)}
				\arrow["{\pi|_P}", from=1-1, to=1-2]
				\arrow["\delta"', dashed, from=1-1, to=2-1]
				\arrow["{\widetilde{f}}"', dashed, from=2-1, to=1-2]
			\end{tikzcd}
			\caption{}
			\label{}
		\end{figure}\\
		Now note that $T$ acts on $P/\Phi(P)$ by conjugation and it acts on the rotation subgroup $C_5$ of $D_{10}$ by conjugation through $\pi(T)$, that is $t\cdot r=\pi(t)r\pi(t^{-1})$, where $C_5=\bigl<r\bigr>$. And observe that \[\widetilde{f}(t\cdot x\Phi(P))=\widetilde{f}(txt^{-1}\Phi(P))=\pi(txt^{-1})=\pi(t)\widetilde{f}(x\Phi(P))\pi(t^{-1})=t\cdot \widetilde{f}(x\Phi(P)),\] for all $t\in T$ and $x\in P$. Thus, the map $\widetilde{f}$ is $T$-equivariant and $\text{ker}(\widetilde{f})$ is a $T$-invariant subspace of $P/\Phi(P)$, whose quotient in $P/\Phi(P)$ is $C_5$ and therefore, the induced action of $T$ on $\frac{P/\Phi(P)}{\text{ker}(\widetilde{f})}$ is non-trivial and has image $\{1,-1\}\le \mathbb{F}_5^{\times}$.\par 
		The action of $T$ on $P/\Phi(P)$ induces a homomorphism $\rho:T\to GL(P/\Phi(P))$. If $\dim(P/\Phi(P))=1$, then $\rho(T)=\{I,-I\}$. Suppose $\dim(P/\Phi(P))\ge 2$ and $\rho(T)\ne \{I,-I\}$, then certainly $\rho(T)\ne 1$. If $-I\in \rho(T)$, then as $\rho(T)$ is a $2$-group, we have $|\rho(T)|\ge 4$ and the fraction of elements of $T$ inducing $-I$ is \[\frac{|\text{ker}(\rho)|}{|T|}=\frac{1}{|\rho(T)|}\le \frac{1}{4}.\] In case $-I\notin \rho(T)$, then the fraction is zero. In $(P/\Phi(P))\rtimes T$, let $t\in T$ be an involution that acts on $P/\Phi(P)$ by $-I$, then each element of the coset $(P/\Phi(P))t$ has order 2 and \[\frac{1}{|P/\Phi(P)|}\sum_{x\in (P/\Phi(P))t}\frac{1}{o(x)}=\frac{1}{2}.\] For the coset corresponding to $I$, the mean \[\frac{1}{|P/\Phi(P)|}\sum_{x\in P/\Phi(P)}\frac{1}{o(x)}=\frac{p-1}{p\cdot|P/\Phi(P)|}+\frac{1}{p}\le \frac{4}{125}+\frac{1}{5}=\frac{29}{125}<\frac{1}{4}.\]
		All other involutions $t'$ of $T$ have a non-zero fixed vector in $P/\phi(P)$. By Lemma \ref{lemma6}, the mean \[\frac{1}{|P/\Phi(P)|}\sum_{x\in (P/\Phi(P))t'}\frac{1}{o(x)}\le \frac{1}{2}\biggl(\frac{1}{5}+\frac{4}{25}\biggr)=\frac{9}{50}<\frac{1}{4}.\] For any non-trivial $t\in T$ different from involutions, $o(t)\ge 4$ and thus the mean over its coset in $(P/\Phi(P))\rtimes T$ is at most $\frac{1}{4}$ and therefore, \[\epsilon((P/\Phi(P))\rtimes T)\le \frac{1}{4}\cdot \frac{1}{2}+\frac{3}{4}\cdot \frac{1}{4}=\frac{5}{16}<\frac{599}{1800}.\] But by Lemma \ref{lemma1}, $\epsilon(G)\le \epsilon((P/\Phi(P))\rtimes T)<\frac{599}{1800}$, a contradiction since $G\to (P/\Phi(P))\rtimes T$ given by $(x,t)\mapsto (x\Phi(P),t)$ where $x\in P$ and $ t\in T$ is a surjection. Therefore, in either case $\rho(T)=\{I,-I\}$.\par 
		It is clear that the kernel $K=\text{ker}(\rho)$ has index 2 in $T$. Now let $A$ be the image of $K$ under the conjugation map $T\to \text{Aut}(P)$. Since $K\le T$ and $T$ is a $2$-group, so $A$ must be $2$-group. By the definition of $A$, every automorphism in $A$ induces the identity on $P/\Phi(P)$. Theorem \ref{burnside} implies that the kernel of $\text{Aut}(P)\to \text{Aut}(P/\Phi(P))$ is a $5$-group. Thus, $A=1$ and consequently $K=C_T(P)$. So \[\epsilon(PK)=\epsilon(P\times K)=\epsilon(P)\cdot \epsilon(K)\le \epsilon(P).\] Suppose that $P$ is non-abelian, then $|P|\ge 25$ and \[\epsilon(P)\le \frac{1}{|P|}\biggl(1+\frac{|P|-1}{5}\biggr)\le \frac{29}{125}.\]
		If $t\in T\setminus K$ has order at least 4, then the mean over $Pt$ is at most $\frac{1}{4}$. For an involution $t\in T\setminus K$, the element $xt$, with $x\in P$, has order 2 exactly when $txt^{-1}=x^{-1}$. So Lemma \ref{potterabelian} when applied on the conjugation by $t$ give at most a fraction $\frac{3}{4}$ of involutions. All other elements of $Pt$ has order at least 10, so the mean over $Pt$ is at most \[\frac{3}{4}\cdot \frac{1}{2}+\frac{1}{4}\cdot \frac{1}{10}=\frac{2}{5}.\] Since $[G:PK]=2$, it follows that \[\epsilon(G)\le \frac{1}{2}\cdot \frac{29}{125}+\frac{1}{2}\cdot\frac{2}{5}=\frac{79}{250}<\frac{599}{1800},\] a contradiction. So $P$ is abelian.\par 
		The action of $T$ on $P$ has image of order 2, since its kernel is $C_T(P)$. In fact its image injects into $\text{Aut}(P/\Phi(P))$ by Theorem \ref{burnside}. The non-identity automorphism $\alpha$ of the image of $T$ in $\text{Aut}(P)$ induces $-I$ on $P/\Phi(P)$, so does the inversion automorphism $\xi$ of $P$. Hence $\alpha\xi$ lies in the kernel of $\text{Aut}(P)\to \text{Aut}(P/\Phi(P))$ and its order divides $2$ as $\alpha$ and $\xi$ commutes. Since kernel of $\text{Aut}(P)\to \text{Aut}(P/\Phi(P))$ is a $5$-subgroup, we have $\alpha=\xi$ and in particular, $T\setminus K$ acts by inversion on $P$. \par
		For $t\in T\setminus K$ and $x\in P$, $(xt)^2=t^2$. Note that $xt$ and $t$ maps to $tK$ under the projection map $G\to T/K$, so both $xt$ and $t$ has even order. Thus, $o(xt)=2o((xt)^2)=2o((t)^2)=o(t)$ and all elements of the coset $Pt$ has same order as $t$. Since $[G:PK]=2$, it follows that 
		\begin{align}\label{eq19}
			\epsilon(G)=\frac{1}{2}\epsilon(P)\epsilon(K)+\frac{1}{2}\cdot\frac{1}{|T\setminus K|}\sum_{t\in T\setminus K}\frac{1}{o(t)}.
		\end{align}
		If $\exp(P)\ge 25$, then the structure theorem for finite abelian groups gives a quotient $C_{25}$ of $P$. From Lemma \ref{lemma1}, $\epsilon(P)\le \epsilon(C_{25})=\frac{13}{125}$. Since $\epsilon(K)\le 1$ and all $t\in T\setminus K$ has even order, it follows from equation (\ref{eq19}) that $\epsilon(G)\le \frac{151}{500}<\frac{599}{1800}$. Therefore, $P$ is elementary abelian $5$-group and $\epsilon(P)\le \frac{9}{25}$. \par
		If the coset $T\setminus K$ of $T$ contains no involutions, then all elements of $T\setminus K$ has order at least 4 and the mean is at most $\frac{1}{4}$. Thus, equation (\ref{eq19}) implies $\epsilon(G)\le \frac{61}{200}<\frac{599}{1800}$, a contradiction. Therefore, $T\setminus K$ contains an involution say $s$. For $u\in K$, $us$ is an involution exactly when $sus^{-1}=u^{-1}$, so if \[q=\frac{|\{u\in K\mid sus^{-1}=u^{-1}\}|}{|K|},\] then
		\begin{align}\label{eq20}
			\frac{1}{|T\setminus K|}\sum_{t\in T\setminus K}\frac{1}{o(t)}\le q\cdot \frac{1}{2}+(1-q)\cdot \frac{1}{4}=\frac{1+q}{4}.
		\end{align} 
		We claim that $q=1$. For if $q<1$ and if $K$ is elementary abelian, then $q=\frac{|C_K(s)|}{|K|}<1$ and hence $q\le \frac{1}{2}$. Moreover, conjugation by $s$ on $K$ is non-trivial, so $|K|\ge 4$ and \[\epsilon(K)\le \frac{1}{2}+\frac{1}{2|K|}\le \frac{1}{2}+\frac{1}{8}=\frac{5}{8}.\] It now follows from equation (\ref{eq19}) and equation (\ref{eq20}) that \[\epsilon(G)\le \frac{1}{2}\cdot \frac{9}{25}\cdot \frac{5}{8}+\frac{1}{2}\cdot \frac{3}{8}=\frac{3}{10}<\frac{599}{1800},\] a contradiction. \par 
		Now if $K$ is not elementary abelian and if $q<1$, then for $|K|=4$, $\epsilon(K)=\frac{1}{2}.$ If $|K|\ge 8$, then $a_2(K)\le \frac{3}{4}$. Indeed if $a_2(K)>\frac{3}{4}$, then by Lemma \ref{potterabelian}, $K$ is abelian. Since $a_2(K)>\frac{3}{4}>\frac{1}{2}$, so $K=\{u\in K\mid u^2=1\}$, and thus $K$ is elementary abelian, a contradiction. As $K$ have $a_2(K)\cdot |K|-1$ involutions and $|K|-a_2(K)\cdot |K|$ elements of order at  least 4, it follows that \begin{align*}
			\epsilon(K)\le \frac{1}{4}+\frac{a_2(K)}{4}+\frac{1}{2|K|}\le \frac{1}{2}.
		\end{align*}
		Thus, if $K$ is not elementary abelian then $\epsilon(K)\le \frac{1}{2}$. Since $q<1$, so in case $K$ is not abelian, then by Lemma \ref{potterabelian}, $q\le \frac{3}{4}$. If $K$ is abelian, then $\{u\in K\mid sus^{-1}=u^{-1}\}$ being the kernel of $u\mapsto u(sus^{-1})$ implies that it is a proper subgroup of $K$, so $q\le \frac{1}{2}<\frac{3}{4}$. Therefore, in either case $q\le \frac{3}{4}$ and hence by equation (\ref{eq19}) and equation (\ref{eq20}), $\epsilon(G)\le \frac{247}{800}<\frac{599}{1800}$, a contradiction. Hence $q=1$ and consequently all elements of $T\setminus K$ are involutions.\par 
		Since conjugation by $s$ inverts every element of $K$, so $K$ is abelian. Since $s$ also inverts $P$, we obtain \[G\cong \operatorname{Dih}(P\times K)\hspace{0.2cm}\text{and}\hspace{0.2cm} \frac{1}{|T\setminus K|}\sum_{t\in T\setminus K}\frac{1}{o(t)}=\frac{1}{2}.\] 
		If $K$ has exponent greater than 2 and $K\not\cong C_4$, the structure theorem for finite abelian groups gives a quotient $C_8$ or $C_4\times C_2$ with reciprocal mean $\frac{5}{16}$ and $\frac{7}{16}$, respectively and therefore, $\epsilon(K)\le \frac{7}{16}$. It follows from equation (\ref{eq19}) that $\epsilon(G)\le \frac{263}{800}<\frac{599}{1800}$, a contradiction. If $K\cong C_4$, then $\epsilon(G)=\frac{1}{4}+\frac{\epsilon(P)}{4}$. Note that $P\cong C_5^d$, with $d\ge 1$. So for $d\ge 2$, $\epsilon(G)\le \frac{77}{250}<\frac{599}{1800}$. For $d=1$, $\epsilon(G)=\frac{17}{50}>\frac{599}{1800}$ and $G\cong \operatorname{Dih}(C_5\times C_4)\cong \operatorname{Dih}(C_{20})=D_{40}.$\par
		If $K\cong C_2^k$ with $k\ge 0$, then inversion fixes $K$ pointwise, so $G\cong \operatorname{Dih}(C_5^d)\times C_2^k$, with \begin{align*}
			\epsilon(G)=\frac{1}{4}+\frac{1}{2}\biggl(\frac{1}{5}+\frac{4}{5^{d+1}}\biggr)\biggl(\frac{1}{2}+\frac{1}{2^{k+1}}\biggr).
		\end{align*}
		Note that $\epsilon(G)$ decreases with both $d$ and $k$. For $d=1$ it is greater than $\frac{17}{50}>\frac{599}{1800}$ for every $k$ and therefore, $G\cong D_{10}\times C_2^k$, ($k\ge 0$). For $k=0$, $\epsilon(G)\ge \frac{7}{20}>\frac{599}{1800}$ for every $d$ and so $G\cong \operatorname{Dih}(C_5^d)$, $(d\ge 2)$. For the remaining $d\ge 2$ and $k\ge 1$, only for $(d,k)=(2,1)$, $\epsilon(G)=\frac{337}{1000}>\frac{599}{1800}$ and $G\cong \operatorname{Dih}(C_5^2)\times C_2$. Therefore, monotonicity of $\epsilon(G)$ excludes every other pair $(d,k)$. Each of the groups obtained satisfies the hypothesis. 
	\end{proof}
	\begin{theorem}\label{theorem5.4}
		Let $G$ be a finite group with $5$ dividing $|G|$. Then $\epsilon(G)>\frac{599}{1800}$ if and only if $G$ is isomorphic to one of
		\[C_5, \hspace{0.2cm} C_5\rtimes C_4\hspace{0.2cm}\text{with faithful action}, \hspace{0.2cm} D_{30}, \hspace{0.2cm} D_{40}, \hspace{0.2cm}\] \[D_{10}\times C_2^k \hspace{0.2cm}(k\ge 0), \hspace{0.2cm}\operatorname{Dih}(C_5^d)\hspace{0.2cm}(d\ge 2), \hspace{0.2cm} \operatorname{Dih}(C_5^2)\times C_2.\]
	\end{theorem}
	\begin{proof}
		Assume that $\epsilon(G)>\frac{599}{1800}$, then $G$ is solvable. Theorem \ref{theorem3.4} excludes all primes which are at least $13$. If $7$ or $11$ divides $|G|$, then the groups obtained by Theorem \ref{theorem3.6} have order relatively prime to $5$, a contradiction. If $3$ divides $|G|$, then certainly $15$ divides $|G|$ and by Proposition \ref{pro4.3}, it follows that $G\cong D_{30}$. Thus, we are left with groups with prime divisors of its order is in $\{2,5\}$. By Corollary \ref{corr}, $G\cong C_5$, $G\cong C_5\rtimes C_4$ with faithful action, or $G$ maps onto $D_{10}$. Thus, it remains to determine groups $G$ satisfying $\epsilon(G)>\frac{599}{1800}$, $\Pi(G)=\{2,5\}$ and it maps onto $D_{10}$. \par 
		Let $G$ be such a group with $L\trianglelefteq G$ be the kernel of surjection $G\to D_{10}$. Choose a chief series of $G$ passing through $L$ whose segment up to $L$ is \[1=N_0< N_1<\dots < N_m=L.\] Thus, $N_{i+1}/N_i$ is a minimal normal subgroup of $G/N_{i}$. Since $G$ is solvable, Lemma \ref{lemma5} implies $N_{i+1}/N_i$ is elementary abelian group. We show by induction that each of the quotient $G/N_i$ has a normal Sylow $5$-subgroup. Certainly this is true for $G/N_m\cong D_{10}$. Let the quotient $Q=G/N_{i+1}$ has a normal Sylow $5$-subgroup $P$ and let $\pi$ be the natural surjection from $Y=G/N_i$ to $Q$ with kernel $V=N_{i+1}/N_i$. Note that both $Y$ and $Q$ maps onto $D_{10}$ and Lemma \ref{lemma1} implies \[\epsilon(Y), \epsilon(Q)\ge \epsilon(G)>\frac{599}{1800}.\] Since $\pi$ is a surjection, $\pi^{-1}(P)\trianglelefteq Y$ and $[Y:\pi^{-1}(P)]=[Q:P]$ is not divisible by 5. If $V$ is a $5$-group, then $\pi^{-1}(P)$ is also a $5$-group and is a normal Sylow $5$-subgroup of $Y$.\par 
		If $V$ is a $2$-group, conjugation on $V$ factors through $Q$, since $V$ is abelian. 
		\begin{figure}[htbp]
			\centering
			\begin{tikzcd}
				Y & {\text{Aut}(V)} \\
				{Q=Y/V}
				\arrow["\delta", from=1-1, to=1-2]
				\arrow["\pi"', dashed,  from=1-1, to=2-1]
				\arrow["\rho"', dashed, from=2-1, to=1-2]
			\end{tikzcd}
			\caption{}
			\label{}
		\end{figure}
		\\Here $\delta(y)(v)=yvy^{-1}$ for all $y\in Y$, $v\in V$ and $\delta=\rho\pi$. If $P$ acts trivially on $V$, then $V\le Z(\pi^{-1}(P))$. Schur-Zassenhaus theorem gives a complement $P_1$ to the normal Hall subgroup $V$ in $\pi^{-1}(P)$ and therefore, $\pi^{-1}(P)=V\times P_1$. Thus, $P_1$ is the unique Sylow $5$-subgroup of $\pi^{-1}(P)$ and is characteristic in $\pi^{-1}(P)$, so is normal in $Y$. Since $[Y:\pi^{-1}(P)]$ is relatively prime to 5, $P_1$ is a Sylow $5$-subgroup of $Y$.\par 
		Now suppose $V$ is a $2$-group on which $P$ acts non-trivially, then by the proof of Theorem \ref{theorem5.3}, it follows that $Q\cong \operatorname{Dih}(P\times K)$ for an abelian 2-group $K$. In particular, each $h\in Q\setminus (P\times K)$ is an involution that inverts $P$. If $\rho(h)=1$, for a fixed $h\in Q\setminus (P\times K)$, then $P$ acts trivially on $V$, a contradiction. Therefore, $\rho(h)\ne 1$ for all $h\in Q\setminus (P\times K)$. 
		By the same argument as in $p=2$ case of Proposition \ref{pro4.2}, the mean over each individual fiber of $h\in Q\setminus (P\times K)$ in $Y$ is at most $\frac{3}{8}$. Thus, the mean on the pre-image of $Q\setminus (P\times K)$ under $\pi$ is at most $\frac{3}{8}$.\par
		For $z\in Q$, \[M(z)=\frac{1}{|V|}\sum_{y\in \pi^{-1}(z)}\frac{1}{o(y)}\le \frac{1}{o(z)}.\] So for $(a,b)\in P\times K$, if $a\ne 1$, then $5$ divides $o((a,b))$, so $M((a,b))\le \frac{1}{5}$. Now if $a=1$ and $b\ne 1$, then $o((a,b))\ge 2$, so $M((a,b))\le \frac{1}{2}$. Lastly if both $a=b=1$, then \[M(1)=\epsilon(V)=\frac{1}{2}+\frac{1}{2|V|}\le \frac{5}{8},\] here the last inequality follows from $|V|\ge 4$. Indeed, $P$ acts non-trivially on $V$ so $\text{Aut}(V)\ne 1$, which is possible if $|V|\ge 4$. The elements $(a,b)\in P\times K$ with $a=1$ accounts for exactly $|K|$ of the $|P||K|$ elements. Thus, their proportion is $\omega=\frac{1}{|P|}\le \frac{1}{5}$. Note that $|P|\ge 5$ as $Q$ maps onto $D_{10}$. Each of their fibers under $\pi$ has mean at most $\frac{5}{8}$ and all remaining fibers $\pi^{-1}((a,b))$ with $a\ne 1$, have mean at most $\frac{1}{5}$. Therefore, the mean over $\pi^{-1}(P\times K)$ is at most \[\omega\cdot \frac{5}{8}+(1-\omega)\cdot \frac{1}{5}\le \frac{1}{5}\cdot \frac{5}{8}+\frac{4}{5}\cdot \frac{1}{5}=\frac{57}{200}. \]
		As $P\times K$ has index 2 in $Q$, the pre-images of $P\times K$ and $Q\setminus (P\times K)$ under $\pi$ have equal size, so \[\epsilon(Y)\le \frac{1}{2}\cdot \frac{3}{8}+\frac{1}{2}\cdot \frac{57}{200}=\frac{33}{100}<\frac{599}{1800},\] a contradiction. This completes the induction and in particular, $G$ has a normal Sylow $5$-subgroup. The remaining groups are now obtained by applying Theorem \ref{theorem5.3}. 
	\end{proof}
	\section{Groups of odd order \\and abelian groups}
	In this section, we classify the odd order groups with $\epsilon(G)>\frac{599}{1800}$ which will be useful in classifying all finite abelian groups with $\epsilon(G)>\frac{599}{1800}$. \par We essentially need the following theorem due to Laffey.
	\begin{theorem}[Laffey \cite{laffey}]\label{theorem6.1}
		Let $G$ be a finite non-trivial $3$-group not of exponent 3, then $a_3(G)\le \frac{7}{9}$.
	\end{theorem}
	\begin{proposition}\label{prop6.2}
		The finite groups of odd order with $\epsilon(G)>\frac{599}{1800}$ are 1, $C_5$, and all finite groups of exponent 3.
	\end{proposition}
	\begin{proof}
		The proof of Theorem \ref{theorem3.4}, Theorem \ref{theorem3.6} and Theorem \ref{theorem5.4} implies $C_5$ is the only group of odd order with prime divisor other than 3. Thus, it remains to study the $3$-groups. If $G$ is a $3$-group of exponent 3, then \[\epsilon(G)=\frac{1}{3}+\frac{2}{3|G|}>\frac{599}{1800}.\] Now if $G$ is a non-trivial $3$-group not of exponent 3, then by Theorem \ref{theorem6.1}, $a_3(G)\le \frac{7}{9}$. So for $|G|\ge 27$, have $a_3(G)\cdot |G|-1$ elements of order 3 and $|G|-a_3(G)\cdot |G|$ elements of order at least 9. It now follows that \begin{align*}
			\epsilon(G)\le \frac{1}{9}+\frac{2}{9}\cdot a_3(G)+\frac{2}{3|G|}\le \frac{25}{81}<\frac{599}{1800},
		\end{align*}
		a contradiction. The only remaining groups are trivial group 1 and $C_9$ and note that $\epsilon(C_9)=\frac{7}{27}<\frac{599}{1800}$. 
	\end{proof}
	\begin{theorem}\label{theorem6.3}
		Let $G$ be a finite abelian group. Then $\epsilon(G)>\frac{599}{1800}$ if and only if $G$ is isomorphic to one of \[1,\hspace{0.2cm}C_2^k\hspace{0.2cm}(k\ge 0), \hspace{0.2cm} C_4\times C_2^k \hspace{0.2cm}(k\ge 0),\hspace{0.2cm}C_4^2, \hspace{0.2cm}\]\[C_3^k \hspace{0.2cm}(k\ge 1),\hspace{0.2cm}C_5,\hspace{0.2cm}C_6, \hspace{0.2cm} C_6\times C_2.\]
	\end{theorem}
	\begin{proof}
		Let $G$ be an abelian group with $\epsilon(G)>\frac{599}{1800}$. If a prime at least 5 divides $|G|$, then in the light of Theorem \ref{theorem3.4}, Theorem \ref{theorem3.6}, Theorem \ref{theorem5.4} and Proposition \ref{prop6.2}, $G\cong C_5$. Otherwise $G=P\times Q$, where $P$ and $Q$ are Sylow $2$-subgroup and Sylow $3$-subgroup of $G$, respectively. Since $|P|$ and $|Q|$ are relatively prime, so $\epsilon(G)=\epsilon(P)\cdot \epsilon(Q)$. Now consider the following cases. \vspace{0.2cm}\\
		\textbf{Case 1.} If $P=1$, then Proposition \ref*{prop6.2} implies $G=1$ or $G$ is a group of exponent 3. In the latter case, $G\cong C_3^k$ with $k\ge 1$.\vspace{0.2cm}\\
		\textbf{Case 2.} If $Q=1$ and $\exp(P)\ge 8$, then $C_8$ appears as a quotient of $P$. Since $\epsilon(P)\le \epsilon(C_8)=\frac{5}{16}<\frac{599}{1800}$, so we must have $\exp(P)\le 4$ and therefore, \[G=P\cong C_4^a\times C_2^k\hspace{0.2cm}\text{with}\hspace{0.2cm}a,k\ge 0.\] Note that $i_2(G)+1=2^{a+k}$ and the remaining $2^{2a+k}-2^{a+k}$ elements of $G$ have order 4. Hence 
		\begin{align}\label{eq21}
			\epsilon(G)&=\frac{1}{2^{2a+k}}\biggl(1+\frac{2^{a+k}-1}{2}+\frac{2^{2a+k}-2^{a+k}}{4}\biggr) \nonumber \\
			& =\frac{1}{4}+\frac{1}{4\cdot 2^a}+\frac{1}{2\cdot 2^{2a+k}}.
		\end{align}
		Thus, for a fixed $k$, equation (\ref{eq21}) decreases with the increase of $a$ and $k$ for fixed $k$ and $a$, respectively. The following are the only possibilities for $a$ and $k$ for which $\epsilon(G)>\frac{599}{1800}$:
		\begin{enumerate}
			\item If $a=0$ and $k\ge 0$, then $\epsilon(G)>\frac{1}{2}$.
			\item If $a=1$ and $k\ge 0$, then $\epsilon(G)>\frac{3}{8}$.
			\item If $a=2$ and $k=0$, then $\epsilon(G)=\frac{11}{32}$.
		\end{enumerate}
	The corresponding groups are $C_2^k$, $C_4\times C_2^k$, and $C_4^2$, where $k\ge 0.$ \vspace{0.2cm}\\
		\textbf{Case 3.} If $P\ne 1$ and $Q\ne 1$, then Lemma \ref{lemma1} implies \[\epsilon(P)\le \frac{1}{2}+\frac{1}{2|P|}\le \frac{3}{4}.\]
		Now, for $|Q|\ge 9$, each non-trivial element of $Q$ has order at least 3, so \[\epsilon(Q)\le \frac{1}{3}+\frac{2}{3|Q|}\le \frac{11}{27}.\] Therefore, \[\epsilon(G)=\epsilon(P)\cdot \epsilon(Q)\le \frac{3}{4}\cdot \frac{11}{27}=\frac{11}{36}<\frac{599}{1800},\] a contradiction. This implies $Q\cong C_3$ and since $\epsilon(C_3)=\frac{5}{9}$, the required inequality becomes \[\epsilon(G)>\frac{599}{1800}\iff \epsilon(P)>\frac{9}{5}\cdot \frac{599}{1800}=\frac{599}{1000}.\] Certainly, $\exp(P)<4$, else $C_4$ appears as a quotient of $P$, so $\epsilon(P)\le \epsilon(C_4)=\frac{1}{2}<\frac{599}{1000}$, a contradiction. Therefore, $P\cong C_2^k$, for $k\ge 1$ and \[\epsilon(P)=\frac{1}{2}+\frac{1}{2^{k+1}}.\] So the only possible values of $k$ are 1 and 2, and the corresponding groups are $C_6$ and $ C_6\times C_2$.
	\end{proof}
	\begin{proof}[Proof of Theorem B]
		Follows from Theorem \ref{theoremimp}, Theorem \ref{theorem3.4}, Theorem \ref{theorem3.6}, Theorem \ref{theorem5.4}, Proposition \ref{prop6.2} and Theorem \ref{theorem6.3}.
	\end{proof}
	\section{conclusion and further research}
	Theorem A establishes $\frac{1800}{599}$ as the least harmonic mean of element orders among finite non-solvable groups and shows that $A_5$ is the only finite group that attains this value. Theorem B classifies those finite groups whose harmonic mean of element orders are below $\frac{1800}{599}$ that have odd order or are abelian or have order divisible by a prime at least 5. Determining the structure of finite non-abelian groups $G$ of order $2^a\cdot3^b$ with $a\ge 1$, $b\ge 0$ and $h_m(G)<\frac{1800}{599}$ would complete the classification problem that is initiated in this paper. 
	\section*{Acknowledgement}
	The first author thanks CSIR, Government of India, for the financial support in the form of JRF (File No. 09/0414(22038)/2025-EMR-I).
	\section*{Conflict of interest}
	The authors declare that they have no conflict of interest.
	\section*{Data availability}
	No data was used for the research described in the article.
	\bibliographystyle{abbrv}
	\bibliography{References} 
\end{document}